\documentclass[11pt,reqno]{amsart}
\usepackage{amsmath,amssymb,amsfonts,mathtools}
\usepackage{esint}
\usepackage{enumerate}
\usepackage{geometry}
\usepackage{hyperref}
\usepackage{color}
\allowdisplaybreaks
\newtheorem{definition}{Definition}[section]
\newtheorem{theorem}{Theorem}[section]
\newtheorem{proposition}{Proposition}[section]
\newtheorem{lemma}{Lemma}[section]

\newtheorem{remark}{Remark}[section]

\newcommand{\R}{\mathbb R}

\newcommand{\tron}[1]{\left( #1 \right)}

\title[Weakly coupled system of semilinear damped $\sigma$-evolution equations]{A new critical curve for a weakly coupled system of semilinear damped $\sigma$-evolution equations with unbounded space-dependent coefficients}
\author{Cung The Anh and Tang Trung Loc$^*$}
\date{}
\thanks{$^* $\textit{Corresponding author:} Tang Trung Loc}

\address{Cung The Anh \hfill\break
	Department of Mathematics, Hanoi National University of Education \hfill\break
	136 Xuan Thuy, Cau Giay, Hanoi, Vietnam}
\email{anhctmath@hnue.edu.vn} 

\address{Tang Trung Loc \hfill\break
	Deparment of Mathematics, Thang Long University \hfill\break
	Nghiem Xuan Yem, Hanoi, Vietnam}
\email {loctt@thanglong.edu.vn}

\begin{document}
	
	\begin{abstract}
		In this paper, we study the Cauchy problem for a class of weakly coupled systems of semilinear damped $\sigma$-evolution equations with space-dependent coefficients. These coefficients behave asymptotically like polynomials in $|x|$ and may grow without bound as $|x| \to \infty$. Our main aim is to prove global existence of mild solutions to these systems with small initial data and to establish their decay rates. In the blow-up part, the interplay between the unbounded coefficients and the fractional Laplacian complicates the use of standard test functions. To overcome this difficulty, we construct a new test function adapted to the spatial growth of the coefficients. The global existence and blow-up results identify the critical curve and show how it depends on the growth rates of the spatial weights.
	\end{abstract}
	
	\maketitle
	
	\section{Introduction}
	\subsection{Motivation of the paper}
	Semilinear damped wave equations have been studied extensively. One of the simplest models is
	\begin{equation}\label{sec1eq1}
		\left\{
		\begin{aligned}
			&u_{tt}(t,x)-\Delta u(t,x)+u_t(t,x)=|u(t,x)|^{p},\quad &&x\in \mathbb{R}^n,\\
			&u(0,x)=u_0(x),u_t(0,x)=u_1(x),\quad &&x\in \mathbb{R}^n,
		\end{aligned}
		\right.
	\end{equation}
	which was first studied by Matsumura \cite{Matsumura1976}. They used the Fourier transform to establish decay estimates for solutions to the linear problem corresponding to \eqref{sec1eq1}. Using these estimates and the Banach fixed-point theorem, one can prove global existence for \eqref{sec1eq1}. Todorova and Yordanov \cite{Todorova2001} then proved that the exponent $p_{\text{Fuj}}=p_{\text{Fuj}}(n)=1+2/n$ is the critical exponent for the nonlinearity $|u(t,\cdot)|^{p}$, guaranteeing the global existence of small data solutions provided that $p>p_{\text{Fuj}}$. 
	
	To study the interaction between two nonlinearities, we consider the weakly coupled system associated with \eqref{sec1eq1}, namely
	\begin{equation}\label{sec1weakeq1}
		\left\{
		\begin{aligned}
			&u_{tt}(t,x)-\Delta u(t,x) +u_t(t,x)=|v(t,x)|^{p},\quad &&x\in \mathbb{R}^n,t\geq 0,\\
			&v_{tt}(t,x)-\Delta v(t,x)+v_t(t,x)=|u(t,x)|^{q},\quad &&x\in \mathbb{R}^n,t\geq 0,\\
			&u(0,x)=u_0(x),u_t(0,x)=u_1(x),\quad &&x\in \mathbb{R}^n,\\
			&v(0,x)=v_0(x),v_t(0,x)=v_1(x),\quad &&x\in \mathbb{R}^n.
		\end{aligned}
		\right.
	\end{equation}
	Nishihara and Wakasugi \cite{Nishihara2014} proved that, for every $n\geq 1$, there exists a small data Sobolev solution to \eqref{sec1weakeq1} if 
	\begin{equation}\label{critcurveweak}
		\frac{pq-1}{\max\{p,q\}+1}>\frac{2}{n}.
	\end{equation}
	The sharpness of condition \eqref{critcurveweak} was established in \cite{Sun2007} by a blow-up argument.
	
	A generalized model of \eqref{sec1eq1}, which is called the semilinear structurally damped $\sigma$-evolution equation, has been considered in the literature. This model is given by
	\begin{equation}\label{sec1eq2}
		\left\{
		\begin{aligned}
			&u_{tt}(t,x)+(-\Delta)^{\sigma}u(t,x)+(-\Delta)^{\delta}u_t(t,x)=|u(t,x)|^{p},\quad &&x\in \mathbb{R}^n,t\geq 0,\\
			&u(0,x)=u_0(x),u_t(0,x)=u_1(x),\quad &&x\in \mathbb{R}^n,
		\end{aligned}
		\right.
	\end{equation}
	for $\delta\in [0,\sigma]$. Pham, Mezadek, and Reissig \cite{Duong2015} derived decay estimates for the linear problem associated with \eqref{sec1eq2} in the three cases $0<\delta<\sigma/2$, $\delta=\sigma/2$, and $\sigma/2<\delta\leq\sigma$. They used the estimates for $\delta=\sigma/2$ to prove global existence of small data solutions to the corresponding semilinear problems. Dao and Reissig \cite{Dao2019} established decay estimates and global existence of small data solutions with additional $L^m$ regularity of the initial data. For $n>\min\{2\delta,\sigma\}$, the critical exponent
	\[
	p_{\mathrm c}=1+\frac{2\sigma}{n-\min\{2\delta,\sigma\}}
	\]
	was obtained for fractional powers in \cite[Theorem 1.2 and Example 6.3]{DAbbiccoFujiwara2021}. The corresponding global existence results for $p>p_{\mathrm c}$ were established for $0<\delta\leq\sigma/2$ in \cite{Duong2015,DAbbiccoEbert2017} and for $\sigma/2<\delta\leq\sigma$ in low space dimensions with $\sigma\ne 1$ in \cite{DAbbiccoEbert2022}, under the assumptions on the initial data in those works. For weakly coupled systems, see \cite{Dao2020}. See also \cite{ADL2024} for recent results on decay rates for this model based on the decay character of the initial data.
	
	Recently, Pham \cite{Duong2023} studied the damped wave equation with a weighted fractional Laplacian
	\begin{equation}\label{eqDuong}
		\left\{
		\begin{aligned}
			&u_{tt}(t,x)+a_1(x)(-\Delta)^{\sigma}u(t,x)+a_2(x)u_t(t,x)=|u(t,x)|^{p},\quad &&x\in \mathbb{R}^n,t\geq 0,\\
			&u(0,x)=u_0(x),u_t(0,x)=u_1(x),\quad &&x\in \mathbb{R}^n,
		\end{aligned}
		\right.
	\end{equation}
	where $a_1(x),a_2(x)$ are continuous functions, $a_1(x)\approx |x|^{\gamma}$ a.e. in $\mathbb{R}^n$ for some $\gamma\in [0, 2\sigma)$, and $a_2(x)$ is approximately constant. The initial data belong to the weighted Hilbert space $L^2(\mathbb{R}^n,a_1(x)^{-1}dx)$. By assuming that the initial data also belong to the weighted space $L^1(\mathbb{R}^n,a_1(x)^{-1}dx)$, Pham first established decay estimates for solutions to the linear problem corresponding to \eqref{eqDuong} and then used the Banach fixed-point theorem to prove global existence of mild solutions for small initial data.
	
	Motivated by \cite{Duong2023}, we study the following weakly coupled system
	\begin{equation}\label{mainsys}
		\left\{
		\begin{aligned}
			&b(x)u_{tt}(t,x)+a(x)(-\Delta)^{\sigma}u(t,x)+b(x)u_t(t,x)=|v(t,x)|^{p}, &&x\in \mathbb{R}^n,t\geq 0,\\
			&b(x)v_{tt}(t,x)+a(x)(-\Delta)^{\sigma}v(t,x)+b(x)v_t(t,x)=|u(t,x)|^{q}, &&x\in \mathbb{R}^n,t\geq 0,\\
			&u(0,x)=u_0(x),u_t(0,x)=u_1(x), &&x\in \mathbb{R}^n,\\
			&v(0,x)=v_0(x),v_t(0,x)=v_1(x), &&x\in \mathbb{R}^n,
		\end{aligned}
		\right.
	\end{equation}
	where $a(x),b(x)$ are continuous functions for which there exist parameters $\alpha,\beta\geq 0$ satisfying
	\begin{equation}\label{sec1con_a(x)_b(x)}
		a(x)\approx |x|^{\alpha}\text{ and }b(x)\approx |x|^{\beta}\text{ a.e. in $\mathbb{R}^n$}.
	\end{equation}
	{\it Our aim is to study the effects of the coefficients $a(x)$ and $b(x)$ on the equations and the weak interaction between the two components through power-type nonlinearities. We focus on identifying the conditions for $p$ and $q$ that guarantee the global existence of small data solutions. Furthermore, we demonstrate the optimality of these conditions by employing a blow-up argument.}
	
	The system \eqref{mainsys} possesses significant practical relevance, as it models wave propagation within complex, nonhomogeneous environments. The term $a(x)(-\Delta)^{\sigma}$ characterizes the spatial heterogeneity of the medium's elastic properties. The fractional Laplacian $(-\Delta)^{\sigma}$ accounts for anomalous diffusion or long-range interactions often observed in fractal-like structures or viscoelastic materials. Meanwhile, the coefficient $b(x)$ represents the nonuniform distribution of mass density and the localized strength of the internal friction or damping effects. When $u=v$, $p=q$, and $b\equiv1$, the system \eqref{mainsys} corresponds to \eqref{eqDuong}. Dividing both sides of
	each equation by $b(x)$, we obtain the following system, which is equivalent to \eqref{mainsys}
	\begin{equation}\label{mainsys2}
		\left\{
		\begin{aligned}
			&u_{tt}(t,x)+b(x)^{-1}a(x)(-\Delta)^{\sigma}u(t,x)+u_t(t,x)=b(x)^{-1}|v(t,x)|^{p},\\
			&v_{tt}(t,x)+b(x)^{-1}a(x)(-\Delta)^{\sigma}v(t,x)+v_t(t,x)=b(x)^{-1}|u(t,x)|^{q},\\
			&u(0,x)=u_0(x),\quad u_t(0,x)=u_1(x),\\
			&v(0,x)=v_0(x),\quad v_t(0,x)=v_1(x),
		\end{aligned}
		\right.
	\end{equation}
	with $b(x)^{-1}a(x)\approx |x|^{\alpha-\beta}$ a.e. in $\mathbb{R}^n$. When $\sigma=1$ and $a(x)=b(x)=|x|^\beta$, setting $u=v$ and
	$p=q$ yields the scalar damped wave equation with the nonlinearity $|x|^{-\beta}|u|^p$ studied by Duong and Dao \cite{DuongDaoWeighted}. For $0<\sigma<1$ and $\beta>0$, the system has not been studied in the literature because of a major difficulty in the blow-up analysis arising from the possible growth of $b(x)$ and the nonlocality of $(-\Delta)^\sigma$. To treat the fractional Laplacian, we need to use a test function with noncompact support. Since $b(x)$ is unbounded for $\beta>0$, the integral obtained by applying H\"older's inequality may diverge. Controlling the fractional Laplacian in the weighted setting therefore motivates the construction of a new test function adapted to the coefficients (see later Section \ref{sec4.1}). This construction constitutes the novelty of the paper. For global existence, we consider small initial data in the weighted energy space with additional $L^m$ integrability, where $1\leq m<2$. The existence and blow-up results identify the critical curve for the coupled nonlinear exponents $p$ and $q$ under the stated hypotheses.
	\medskip
	
	We set $B:=b(x)^{-1}a(x)(-\Delta)^{\sigma}$. This operator can be considered as $|x|^{\alpha-\beta}(-\Delta)^{\sigma}$. We define the weight function $\rho(x):=b(x)a(x)^{-1}\approx |x|^{\beta-\alpha}$ and the space 
	\[
	X_{\sigma,\rho}:=\left\{u\in L^2\tron{\mathbb{R}^n,\rho(x)dx}: (-\Delta)^{\sigma}u\in L^2\tron{\mathbb{R}^n,\rho^{-1}(x)dx}\right\}.
	\]
	The following proposition follows from \cite[Theorem 1.3]{Muratori2016}.
	\begin{proposition}\label{prop_B}
		Let $\sigma\in (0,1)$, $n>2\sigma$, and $\alpha-\beta\in [0,2\sigma)$. Then the operator $B$ is a nonnegative, densely defined, self-adjoint operator in $L^2(\mathbb{R}^n,\rho(x)dx)$ with the domain $\mathcal{D}(B)=X_{\sigma,\rho}\subset L^2(\mathbb{R}^n,\rho(x)dx)$. Moreover, $B$ is associated with the Dirichlet form 
		\[
		Q(u,u):=\|u\|^2_{\dot{H}^{\sigma}}=\frac{c_{n,\sigma}}{2}\int_{\mathbb{R}^n}\int_{\R^n}\frac{(u(x)-u(y))^2}{|x-y|^{n+2\sigma}}\;dx\;dy
		\]
		with $D(Q)=D(\sqrt{B})=L^2(\mathbb{R}^n,\rho(x)dx)\cap \dot{H}^{\sigma}$. The operator $-B$ generates a Markov contraction semigroup on $L^2(\mathbb{R}^n,\rho(x)dx)$. In particular, for all $p\in [1,\infty]$, there exists a contraction semigroup $S_p(t)$ on $L^p(\mathbb{R}^n,\rho(x)dx)$, consistent with $S_2(t)$ on $L^2(\mathbb{R}^n,\rho(x)dx)\cap L^p(\mathbb{R}^n,\rho(x)dx)$. This semigroup is also analytic with a suitable angle $\theta_{p}>0$ for all $p\in (1,\infty)$. For $\sigma=1$, the same conclusions hold with $Q(u,u)=\int_{\R^n}|\nabla u(x)|^2\,dx$ on $D(Q)=L^2_\rho\cap\dot{H}^1$ (see the introduction of \cite{Grillo2015Cal}). 
	\end{proposition}
	
	Following the approach in \cite{Duong2021}, we first establish decay estimates for the linear solutions. We then use $b(x)^{-1}|v(t,x)|^{p}$ and $b(x)^{-1}|u(t,x)|^{q}$ as the nonlinear terms and derive a solution formula for the semilinear problem using Duhamel's principle. Finally, we apply the Banach fixed-point theorem to prove global existence.\medskip
	
	\textbf{Notation}
	\begin{itemize}
		\item[$\bullet$] We write $f\lesssim g$ when there exists a constant $C>0$ such that $f\le Cg$, and $f \approx g$ when $g\lesssim f\lesssim g$.
		\item[$\bullet$] As usual, the spaces $H^a$ and $\dot{H}^a$ with $a \ge 0$ denote the Bessel and Riesz potential spaces based on $L^2$, respectively.
		\item[$\bullet$] For a given number $s \in \mathbb{R}$, we denote $[s]^{+}:= \max \big\{s,0\big\}$. 
		\item[$\bullet$] We write $|x|:= \sqrt{x_1^2+x_2^2+\cdots+ x_n^2}$ for the Euclidean norm of $x \in \mathbb{R}^n$ and set $\langle x\rangle:=\sqrt{1+|x|^2}$.
		\item[$\bullet$] We use the weighted spaces $L^m_{\rho}$ and $H^s_{\rho}$ on $\mathbb{R}^n$, which are defined as $L^m_{\rho}:=L^m(\mathbb{R}^n,\rho(x)dx)$ and $H^s_{\rho}:=H^s(\mathbb{R}^n,\rho(x)dx)$. For the weight function $\rho(x)$, we also denote by $X_{\sigma,\rho}$ the space of all functions $u\in L^2_{\rho}$ such that $(-\Delta)^{\sigma}u$ belongs to $L^2_{\rho^{\prime}}$ with $\rho^{\prime}:=\rho^{-1}$. For further properties of the space $X_{\sigma,\rho}$, we refer the reader to Proposition 3.6 in \cite{Muratori2016}.
		\item[$\bullet$] For a nonnegative self-adjoint operator $B$, we denote by $B^{k}$ its $k$-th power, with domain $\mathcal{D}(B^k)$.
		\item[$\bullet$] Finally, we introduce notation for the data space. For a nonnegative self-adjoint operator $B$ defined on the Hilbert space $L^2_{\rho}$, we define the space $\mathcal{A}_{m,p,q}:=(L^m_{\rho}\cap \mathcal{D}(B^{p}))\times (L^m_{\rho}\cap \mathcal{D}(B^{q}))$ for $m\in [1,2)$ and $p,q\geq 0$, with the norm
		\[
		\|(w_1,w_2)\|_{\mathcal{A}_{m,p,q}}:=\|w_1\|_{L^m_{\rho}}+\|w_1\|_{L^2_{\rho}}+\|B^{p}w_1\|_{L^2_{\rho}}+\|w_2\|_{L^m_{\rho}}+\|w_2\|_{L^2_{\rho}}+\|B^{q} w_2\|_{L^2_{\rho}}.
		\]
	\end{itemize}
	\subsection{Main results}
	The main theorems can be stated as follows:
	\begin{theorem}\label{thr1.1}
		Let $\sigma\in (0,1]$, $m\in [1,2)$, $\alpha-\beta\in [0,2\sigma)$, and $\max\{2\sigma,\alpha+\beta\}<n\leq (4\sigma-m(\alpha+\beta))/(2-m)$. Assume that the functions $a(x),b(x)$ satisfy \eqref{sec1con_a(x)_b(x)}. Suppose that $p,q$ satisfy
		\begin{equation}\label{thr1_con_critcurve}
			\frac{pq-1}{\max\{p,q\}+1}>\frac{m(2\sigma-\alpha)}{n-\alpha+\beta}
		\end{equation}
		and 
		\begin{equation}\label{thr1_con_WGN}
			\frac{2}{m}\leq p,q\leq \frac{n-\alpha-\beta}{n-2\sigma}.
		\end{equation}
		Then there exists a constant $\varepsilon>0$ such that, for all initial data
		\[
		\begin{aligned}
			\tron{(u_0,u_1),(v_0,v_1)}\in &\mathcal{A}:=((\mathcal{D}(\sqrt{B})\cap L^m_{\rho})\times (L^2_{\rho}\cap L^m_{\rho}))^2
		\end{aligned}
		\]
		satisfying $\|((u_0,u_1),(v_0,v_1))\|_{\mathcal{A}}\leq \varepsilon$, the Cauchy problem \eqref{mainsys2} admits a unique global (in time) solution 
		\[
		(u,v)\in (C([0,\infty),\mathcal{D}(\sqrt{B}))\cap C^1([0,\infty),L^2_{\rho }))^2.
		\]
		Furthermore, the following estimates hold
		\[
		\begin{aligned}
			&\|u(t,\cdot)\|_{L^2_{\rho}}\lesssim (1+t)^{-\frac{n-\alpha+\beta}{2\sigma-\alpha+\beta}\tron{\frac{1}{m}-\frac{1}{2}}+\varepsilon(p)}(\|(u_0,u_1)\|_{\mathcal{A}_{m,1/2,0}}+\|(v_0,v_1)\|_{\mathcal{A}_{m,1/2,0}}),\\
			&\|\sqrt{B}u(t,\cdot)\|_{L^2_{\rho}}\lesssim (1+t)^{-\frac{n-\alpha+\beta}{2\sigma-\alpha+\beta}\tron{\frac{1}{m}-\frac{1}{2}}-\frac{1}{2}+\varepsilon(p)}(\|(u_0,u_1)\|_{\mathcal{A}_{m,1/2,0}}+\|(v_0,v_1)\|_{\mathcal{A}_{m,1/2,0}}),\\
			&\|u_t(t,\cdot)\|_{L^2_{\rho}}\lesssim (1+t)^{-\frac{n-\alpha+\beta}{2\sigma-\alpha+\beta}\tron{\frac{1}{m}-\frac{1}{2}}-1+\varepsilon(p)}\log(e+t)(\|(u_0,u_1)\|_{\mathcal{A}_{m,1/2,0}}+\|(v_0,v_1)\|_{\mathcal{A}_{m,1/2,0}}),\\ 
			&\|v(t,\cdot)\|_{L^2_{\rho}}\lesssim (1+t)^{-\frac{n-\alpha+\beta}{2\sigma-\alpha+\beta}\tron{\frac{1}{m}-\frac{1}{2}}+\varepsilon(q)}(\|(u_0,u_1)\|_{\mathcal{A}_{m,1/2,0}}+\|(v_0,v_1)\|_{\mathcal{A}_{m,1/2,0}}),\\
			&\|\sqrt{B}v(t,\cdot)\|_{L^2_{\rho}}\lesssim (1+t)^{-\frac{n-\alpha+\beta}{2\sigma-\alpha+\beta}\tron{\frac{1}{m}-\frac{1}{2}}-\frac{1}{2}+\varepsilon(q)}(\|(u_0,u_1)\|_{\mathcal{A}_{m,1/2,0}}+\|(v_0,v_1)\|_{\mathcal{A}_{m,1/2,0}}),\\
			&\|v_t(t,\cdot)\|_{L^2_{\rho}}\lesssim (1+t)^{-\frac{n-\alpha+\beta}{2\sigma-\alpha+\beta}\tron{\frac{1}{m}-\frac{1}{2}}-1+\varepsilon(q)}\log(e+t)(\|(u_0,u_1)\|_{\mathcal{A}_{m,1/2,0}}+\|(v_0,v_1)\|_{\mathcal{A}_{m,1/2,0}}), 
		\end{aligned}
		\]
		for all $t>0$, where 
		\begin{equation}\label{def_varepsilon}
			\varepsilon(z)=
			\left\{
			\begin{aligned}
				&1-\frac{n-\alpha+\beta}{m(2\sigma-\alpha+\beta)}(z-1)-\frac{\beta}{2\sigma-\alpha+\beta}&\text{ if }z<1+\frac{m(2\sigma-\alpha)}{n-\alpha+\beta}, \\
				&\delta\text{ \rm{(a sufficiently small positive constant)}} &\text{ if }z=1+\frac{m(2\sigma-\alpha)}{n-\alpha+\beta},\\
				&0 &\text{ if }z>1+\frac{m(2\sigma-\alpha)}{n-\alpha+\beta}.
			\end{aligned}
			\right.
		\end{equation}
	\end{theorem}
	\begin{remark}
		{\rm
			Let us discuss the conditions on $p, q$, and $n$ in Theorem \ref{thr1.1}. Condition \ref{thr1_con_WGN} arises from the application of the weighted Gagliardo-Nirenberg inequality, while the condition $n \leq (4\sigma-m(\alpha+\beta))/(2-m)$ ensures that the range for $p$ and $q$ is non-empty. In the case of constant coefficients $a,b>0$ (for which $\alpha=\beta=0$), condition \ref{thr1_con_critcurve} coincides with the sharp condition
			\[
			\frac{pq-1}{\max\{p,q\}+1} > \frac{2m\sigma}{n}
			\]
			obtained by Dao in \cite{Dao2020}. Specifically, the solution blows up in finite time if $(pq-1)/(\max\{p,q\}+1) < 2m\sigma/n$. It is natural to ask whether condition \ref{thr1_con_critcurve} remains sharp for $\alpha \geq \beta > 0$. We will provide a positive answer to this question in Theorem \ref{thr4.1} and Theorem \ref{thr4.2}.
		}
	\end{remark}
	\begin{remark}
		{\rm
			When $u=v$, $p=q$, and $b(x)\equiv 1$, the system \eqref{mainsys} becomes the equation
			\begin{equation}\label{sec1eq1a}
				\left\{
				\begin{aligned}
					&u_{tt}(t,x)+a(x)(-\Delta)^{\sigma}u(t,x)+u_t(t,x)=|u(t,x)|^{p},\\
					&u(0,x)=u_0(x),u_t(0,x)=u_1(x).
				\end{aligned}
				\right.
			\end{equation}
			Theorem \ref{thr1.1} implies that when $p\in \left[2/m, (n-\alpha)/(n-2\sigma)\right]$ and $p>p_{\text{crit}}:=1+(m(2\sigma-\alpha))/(n-\alpha)$, there exists a unique global (in time) mild solution to \eqref{sec1eq1a}. In particular, when $m=1$, we recover the result recently obtained by Pham in \cite{Duong2023}. When $a(x)=c\,b(x)$ for a constant $c>0$, we obtain a system of damped $\sigma$-evolution equations with constant linear coefficients and weighted nonlinearities. For $\sigma=1$, this model has been investigated recently in \cite{DuongDaoWeighted}.  
		}
	\end{remark}
	Next, we consider the case in which $p,q$ lie on the curve $(pq-1)/(\max\{p,q\}+1)=m(2\sigma-\alpha)/(n-\alpha+\beta)$ with $m>1$.
	\begin{theorem}\label{thr1.2}
		The conclusion of Theorem \ref{thr1.1} remains valid when
		\begin{equation}\label{thr1.2_critcurve}
			\frac{pq-1}{\max\{p,q\}+1}=\frac{m(2\sigma-\alpha)}{n-\alpha+\beta}  
		\end{equation}
		with $m>1$, provided that we replace condition \ref{thr1_con_WGN} by 
		\begin{equation}\label{newcon}
			\frac{2}{m}<p,q\leq \frac{n-\alpha-\beta}{n-2\sigma}
		\end{equation}    
		and the definition of $\varepsilon(z)$ in \eqref{def_varepsilon} by 
		\[
		\varepsilon(z)=
		\left\{
		\begin{aligned}
			&1-\frac{n-\alpha+\beta}{m(2\sigma-\alpha+\beta)}(z-1)-\frac{\beta}{2\sigma-\alpha+\beta}&\text{ if }z\leq  1+\frac{m(2\sigma-\alpha)}{n-\alpha+\beta}, \\
			&0 &\text{ if }z>1+\frac{m(2\sigma-\alpha)}{n-\alpha+\beta}.
		\end{aligned}
		\right.
		\]
	\end{theorem}
	Next, we demonstrate that condition \ref{thr1_con_critcurve} is indeed critical by proving a blow-up result when $p,q$ lie below the critical curve. To begin with, we define a weak solution to \eqref{mainsys}.
	\begin{definition}\label{weaksolution}
		Let $p,q>1$, $m\in[1,2)$, and $u_j,v_j\in L^m_\rho$ for $j=0,1$. A pair $(u,v)\in C([0,\infty);L^2_\rho)^2$ is called a global (in time) weak solution to \eqref{mainsys2} if $a(x)^{-1}|v|^p,a(x)^{-1}|u|^q \in L^1_{\mathrm{loc}}([0,\infty)\times\mathbb R^n)$ and the following identities hold: 
		\[
		\begin{aligned}
			&\int_0^\infty\int_{\R^n}
			u(t,x)\bigl[\rho(x)(\partial_t^2-\partial_t)+(-\Delta)^\sigma\bigr]\phi(t,x)\,dx\,dt\\
			&\quad-\int_{\R^n}\rho(x)u_1(x)\phi(0,x)\,dx
			+\int_{\R^n}\rho(x)u_0(x)(\phi_t(0,x)-\phi(0,x))\,dx\\
			&=\int_0^\infty\int_{\R^n}a(x)^{-1}|v(t,x)|^p\phi(t,x)\,dx\,dt,\\
			&\int_0^\infty\int_{\R^n}
			v(t,x)\bigl[\rho(x)(\partial_t^2-\partial_t)+(-\Delta)^\sigma\bigr]\phi(t,x)\,dx\,dt\\
			&\quad-\int_{\R^n}\rho(x)v_1(x)\phi(0,x)\,dx
			+\int_{\R^n}\rho(x)v_0(x)(\phi_t(0,x)-\phi(0,x))\,dx\\
			&=\int_0^\infty\int_{\R^n}a(x)^{-1}|u(t,x)|^q\phi(t,x)\,dx\,dt,
		\end{aligned}
		\]
		for every nonnegative test function $\phi\in C_c^2([0,\infty);L^2_\rho)$ satisfying
		\[
		(-\Delta)^\sigma\phi\in L^1\big((0,\infty);L^2_{\rho^{-1}}\big),\qquad \phi(0,\cdot),\ \partial_t\phi(0,\cdot)\in L^\infty(\mathbb R^n).
		\]
	\end{definition}
	\begin{theorem}\label{thr4.1}
		Let $p,q>1$, $\sigma\in (0,1]$, $m\in [1,2)$, $\beta\geq 0$, $\alpha-\beta\in [0,2\sigma)$, and $n>2\sigma$. For $0<\sigma<1$, assume in addition that there exists $c_\infty>0$ such that
		\begin{equation}\label{as_rho_infty}
			\rho(x)=c_\infty |x|^{-\alpha+\beta}
			\bigl(1+O(|x|^{-2\sigma})\bigr),\qquad |x|\to\infty.
		\end{equation}
		We choose initial data with $u_0=v_0=0$ and $u_1,v_1\in L^m_{\rho}$ satisfying
		\begin{equation}\label{thr4.1_initialdata_con_m=1}
			\int_{\mathbb{R}^n}\rho(x)u_1(x)\;dx>0\text{ and }\int_{\mathbb{R}^n}\rho(x)v_1(x)\;dx>0\text{ if }m=1,
		\end{equation}
		\begin{equation}\label{thr4.1_initialdata_con_m>1}
			\left\{
			\begin{aligned}
				&u_1(x)\geq c|x|^{-\frac{n-\alpha+\beta}{m}}\log(e+|x|)^{-1},\\
				&v_1(x)\geq c|x|^{-\frac{n-\alpha+\beta}{m}}\log(e+|x|)^{-1},
			\end{aligned}
			\right.
			\text{ for $|x|\geq 1$ if $m>1$},
		\end{equation}
		for an arbitrary $c>0$. Assume further that 
		\begin{equation}\label{thr4.1_critcurve}
			\frac{pq-1}{\max\{p,q\}+1}<\frac{m(2\sigma-\alpha)}{n-\alpha+\beta}.
		\end{equation}
		Then there is no global (in time) weak solution to \eqref{mainsys2}.
	\end{theorem}
	\begin{theorem}\label{thr4.2}
		The statement of Theorem \ref{thr4.1} still holds in the case $m=1$, provided that \eqref{thr4.1_critcurve} is replaced by
		\begin{equation}\label{thr4.2_critcurve}
			\frac{pq-1}{\max\{p,q\}+1}=\frac{2\sigma-\alpha}{n-\alpha+\beta}.
		\end{equation}
	\end{theorem}
	\begin{remark}
		{\rm
			Theorems \ref{thr1.1}, \ref{thr4.1}, and \ref{thr4.2} establish the sharpness of the threshold in \eqref{thr1_con_critcurve} within the range \eqref{thr1_con_WGN} for the initial data specified in Theorem \ref{thr4.1} and under the asymptotic condition \eqref{as_rho_infty} when $0<\sigma<1$. For $m=\sigma=1$ and $a=b\equiv1$, the subcritical conclusion agrees with the corresponding result in \cite{DaoSon2022}. In the case $\alpha \geq 2\sigma$, condition \ref{thr1_con_critcurve} is trivially satisfied for all $p, q > 1$. If $\alpha < 2\sigma$, the test function method gives nonexistence of global weak solutions provided that $p$ and $q$ satisfy
			\[
			\begin{cases}
				\frac{pq-1}{\max\{p,q\}+1} < \frac{m(2\sigma-\alpha)}{n-\alpha+\beta} & \text{if $m>1$}, \\
				\frac{pq-1}{\max\{p,q\}+1} \leq \frac{2\sigma-\alpha}{n-\alpha+\beta} & \text{if $m=1$}.
			\end{cases}
			\]
			We thus identify the following critical curve for the system \eqref{mainsys}
			\begin{equation}
				\frac{pq-1}{\max\{p,q\}+1}=\frac{m(2\sigma-\alpha)}{n-\alpha+\beta}.
			\end{equation}
		}
	\end{remark}
	\begin{remark}
		{\rm
			We consider initial data in the weighted spaces $L^m_{\rho}$ with $1\leq m<2$. This extends the $L^1_{\rho}$ framework considered in \cite{Duong2023}. We also treat equations and systems with Hardy--Hénon-type nonlinearities $\big\{|x|^{-\beta}|u(t,x)|^{p}\big\}_{\beta\geq 0,p>1}$, a class that has been studied in \cite{Ikeda2024} for heat equations. To the best of the authors' knowledge, there are very few results concerning this kind of nonlinearity for semilinear damped $\sigma$-evolution equations.
		}
	\end{remark}
	\section{Estimates for solutions of the linear Cauchy problems}
	In this section, we use the diffusion phenomenon to study the asymptotic behavior of certain classes of abstract dissipative hyperbolic equations. Radu et al. \cite{Radu2011} introduced this approach, and Pham \cite{Duong2023} applied it to the linear part of damped $\sigma$-evolution equations with unbounded coefficients.
	\subsection{Diffusion phenomenon}
	We consider the following linear problem:
	\begin{equation}\label{eqlin1}
		\left\{
		\begin{aligned}
			&u_{tt}(t,x)+Bu(t,x)+u_t(t,x)=0,\quad &&x\in \mathbb{R}^n,t\geq 0,\\
			&u(0,x)=u_0(x),u_t(0,x)=u_1(x),\quad &&x\in \mathbb{R}^n,
		\end{aligned}
		\right.
	\end{equation}
	where $B=b(x)^{-1}a(x)(-\Delta)^{\sigma}$ is a nonnegative self-adjoint operator on $L^2_\rho$ with domain $X_{\sigma,\rho}$. The corresponding parabolic problem reads
	\begin{equation}\label{eqlin2}
		\left\{
		\begin{aligned}
			&v_t(t,x)+Bv(t,x)=0,\quad &&x\in \mathbb{R}^n,t\geq 0,\\
			&v(0,x)=v_0(x),\quad &&x\in \mathbb{R}^n.
		\end{aligned}
		\right.
	\end{equation}
	Using the spectral method, one can obtain the explicit formula for the solution to \eqref{eqlin1} as follows:
	\[
	u(t,\cdot) = e^{-t/2} \left[ \cos\left(t\sqrt{B-1/4}\right) u_0 + \frac{\sin\left(t\sqrt{B-1/4}\right)}{\sqrt{B-1/4}} \left(\frac{u_0}{2} + u_1\right) \right], t > 0.
	\]
	Since $-B$ generates a contraction semigroup on $L^2_{\rho}$ (see Proposition \ref{prop_B}), the solution to \eqref{eqlin2} is given by $v(t,x) = e^{-tB} v_0$. The following proposition shows that the asymptotic behavior of $u(t,\cdot)$ and $v(t,\cdot)$ is remarkably similar for large $t$.
	\begin{proposition}\cite{Radu2011}\label{prop2.1}
		Let $u(t,\cdot)$ and $v(t,\cdot)$ be solutions to problems \eqref{eqlin1} and \eqref{eqlin2}, respectively. If we choose $v_0=u_0+u_1$, the difference between the two solutions satisfies the following estimates
		\begin{equation}\label{prop2.1eq1}
			\begin{aligned}
				\big\|B^k(u(t,\cdot)-v(t,\cdot))\big\|_{L^2_\rho}&\lesssim  t^{-1-k}\left(\big\|e^{-t B/ 2}u_0\big\|_{L^2_\rho}+\big\|e^{-t B / 2}u_1\big\|_{L^2_\rho}\right)\\
				&\qquad\qquad+e^{-t/16}\left(\big\|B^k u_0\big\|_{L^2_\rho}+\big\|B^{[k-1/2]^{+}} u_1\big\|_{L^2_\rho}\right),
			\end{aligned}
		\end{equation}
		\begin{equation}\label{prop2.1eq2}
			\begin{aligned}
				\big\|B^k(u_t(t,\cdot)-v_t(t,\cdot))\big\|_{L^2_\rho}&\lesssim t^{-2-k}\tron{\big\|e^{-tB/2}u_0\big\|_{L^2_\rho}+\big\|e^{-tB/2}u_1\big\|_{L^2_\rho}}\\
				&\qquad\qquad+e^{-t/16}\tron{\big\|B^{k+1/2}u_0\big\|_{L^2_\rho}+\big\|B^{k}u_1\big\|_{L^2_\rho}},
			\end{aligned}
		\end{equation}
		for $k\geq 0$ and $t\geq 1$.
	\end{proposition}
	The next step is to estimate the semigroup operator $e^{-tB}$. 
	\subsection{Estimates for the semigroup in the \texorpdfstring{$L^m$}{Lm} framework}
	It was proved by Coulhon in \cite{Coulhon1992} that estimates for the operator norm of the semigroup $e^{-tA}$ are equivalent to certain interpolation inequalities for the generator $-A$. Based on this result, we will derive estimates for the semigroup generated by $-b(x)^{-1}a(x)(-\Delta)^{\sigma}$.
	\begin{proposition}\cite[Theorem 2]{Coulhon1992}\label{Prop_Coulhon}
		Let $p,q$ be fixed constants satisfying $1\leq p< q<+\infty$, and let $r$ be a positive constant. Suppose that $\{T_t\}_{t\geq 0}$ is a semigroup with infinitesimal generator $-A$. Assume that $\{T_t\}_{t\geq 0}$ is bounded on $L^p(\Omega,\mu)$ and is a bounded analytic semigroup on $L^q(\Omega,\mu)$, where $(\Omega,\mu)$ is a $\sigma$-finite measure space. Then the following properties are equivalent.
		\begin{enumerate}[i)]
			\item $\|T\|_{p\to q}\leq Ct^{-\frac{r}{2}\tron{\frac{1}{p}-\frac{1}{q}}}$.
			\item $\|f\|_{q}\leq C\|f\|^{\theta}_{p}\|A^{s/2}f\|^{1-\theta}_{q}$, with $\theta=\frac{s}{r\tron{\frac{1}{p}-\frac{1}{q}}+s}$, $\forall f\in L^p\cap D(A^{s/2})$, for some (equivalently, for all) $s>0$.
		\end{enumerate}
		Here, we use the notation $\|f\|_{p}:=\|f\|_{L^p(\Omega,\mu)}$.
	\end{proposition}
	To apply this proposition, we first prove the following lemma.
	\begin{lemma}\label{lem3.1}
		For all functions $f\in L^m_{\rho}(\mathbb{R}^n)\cap D(\sqrt{B})$ with $m\in [1, 2)$ and $n>2\sigma$, the following estimate holds
		\[
		\|f\|_{L^2_{\rho}}\lesssim \|f\|^{1-\theta}_{L^m_{\rho}}\|\sqrt{B}f\|^{\theta}_{L^2_{\rho}}
		\]
		for $\theta:=2\nu/(1+2\nu)$ and 
		\[
		\nu:=\frac{n-\alpha+\beta}{2\sigma-\alpha+\beta}\tron{\frac{1}{m}-\frac{1}{2}}.
		\]
	\end{lemma}
	\begin{proof}
		Our proof is inspired by the proof of Lemma 1 in \cite{Duong2023}. Let $\gamma:=m\nu+\frac{m}{2}$. Since $m\in [1, 2)$, we deduce that $\gamma>1$. Using H\"older's inequality, we have 
		\[
		\|f\|_{L^2_{\rho}}\leq \|f\|^{m/2\gamma}_{L^m_{\rho}}\|f\|^{\frac{2\gamma-m}{2\gamma}}_{L^{\frac{2\gamma-m}{\gamma-1}}_{\rho}}.
		\]
		The definitions give the following identities
		\[
		\theta=\frac{2\gamma-m}{2\gamma};\quad 1-\theta=\frac{m}{2\gamma}; \quad \|\sqrt{B}f\|_{L^2_{\rho}}=\|f\|_{\dot{H}^{\sigma}}.
		\]
		It is therefore sufficient to show that 
		\[
		\|f\|_{L^{\frac{2\gamma-m}{\gamma-1}}_{\rho}}\leq C\|(-\Delta)^{\sigma/2}f\|_{L^{2}}.
		\]
		With $s=(\alpha-\beta)(\gamma-1)/(\sigma(2\gamma-m))$, we apply the fractional Sobolev inequality (Theorem 6.5 in \cite{Nezza2012}) and the fractional Hardy inequality (Theorem 3.1 in \cite{Haja2012}) to obtain
		\[
		\|f\|_{L^{\frac{2\gamma-m}{\gamma-1}}_{\rho}}\lesssim \left\|\tron{\frac{|f|}{|x|^{\sigma}}}^{s}|f|^{1-s}\right\|_{L^{\frac{2\gamma-m}{\gamma-1}}}\leq \left\|\frac{f}{|x|^{\sigma}}\right\|^{s}_{L^2}\|f\|^{1-s}_{L^{\frac{2n}{n-2\sigma}}}\lesssim \|(-\Delta)^{\sigma/2}f\|_{L^2}.
		\]
		This completes the proof.
	\end{proof}
	\begin{proposition}\label{prop2.2}
		For $1\leq m\leq 2$, the operator $-B$ generates a semigroup $\{e^{-tB}\}$ with the smoothing estimate
		\begin{equation}
			\|e^{-tB}\|_{L^m_{\rho}\to L^2_{\rho}}\lesssim t^{-\frac{n-\alpha+\beta}{2\sigma-\alpha+\beta}\tron{\frac{1}{m}-\frac{1}{2}}}.
		\end{equation}
	\end{proposition}
	\begin{proof}
		For $m=2$, the statement is straightforward since $\{e^{-tB}\}$ is a contraction semigroup on $L^2_{\rho}$. For $m \in [1, 2)$, Proposition \ref{prop_B} implies that $-B$ generates a semigroup $\{e^{-tB}\}_{t \geq 0}$ that is bounded on $L^m_{\rho}$ and is bounded and analytic on $L^2_{\rho}$. Hence, it satisfies the assumptions of Proposition \ref{Prop_Coulhon}. By invoking Lemma \ref{lem3.1}, we obtain the following estimate for the semigroup $\{e^{-tB}\}$:
		\[
		\|e^{-tB}\|_{L^m_{\rho}\to L^2_{\rho}}\lesssim t^{-\frac{n-\alpha+\beta}{2\sigma-\alpha+\beta}\tron{\frac{1}{m}-\frac{1}{2}}}.
		\]
	\end{proof}
	
	\begin{proposition}\label{prop2.3}
		Let $\sigma\in (0,1]$ and suppose that the continuous functions $a(x),b(x)$ satisfy \eqref{sec1con_a(x)_b(x)}. Assume that $n>2\sigma$ and $\alpha-\beta\in[0,2\sigma)$. Then, for the weight function $\rho(x):=b(x)a(x)^{-1}$, the mild solution to the linear problem associated with \eqref{mainsys} satisfies the following $(L^m_{\rho}\cap L^2_{\rho})-L^2_{\rho}$ estimates for $k\geq 0$ and for all $t>0$
		\begin{align}
			&\|B^{k}u(t,\cdot)\|_{L^2_{\rho}}\lesssim (1+t)^{-\frac{n-\alpha+\beta}{2\sigma-\alpha+\beta}\tron{\frac{1}{m}-\frac{1}{2}}-k}\tron{\|u_0\|_{L^m_{\rho}}+\|u_1\|_{L^m_{\rho}}+\|B^{k}u_0\|_{L^2_{\rho}}+\|B^{[k-1/2]^{+}}u_1\|_{L^2_{\rho}}}, \label{prop2.3eq1}\\
			&\|u_t(t,\cdot)\|_{L^2_{\rho}}\lesssim (1+t)^{-\frac{n-\alpha+\beta}{2\sigma-\alpha+\beta}\tron{\frac{1}{m}-\frac{1}{2}}-1}\tron{\|u_0\|_{L^m_{\rho}}+\|u_1\|_{L^m_{\rho}}+\|B^{1/2}u_0\|_{L^2_{\rho}}+\|u_1\|_{L^2_{\rho}}}, \label{prop2.3eq2}
		\end{align}
		and the $L^2_{\rho}-L^2_{\rho}$ estimates 
		\begin{align}
			\|B^ku(t,\cdot)\|_{L^2_{\rho}}&\lesssim (1+t)^{-k}\tron{\|u_0\|_{L^2_{\rho}}+\|B^{k}u_0\|_{L^2_{\rho}}+\|u_1\|_{L^2_\rho}+\|B^{[k-1/2]^+}u_1\|_{L^2_{\rho}}}, \label{prop2.3eq3}\\
			\|u_t(t,\cdot)\|_{L^2_{\rho}}&\lesssim (1+t)^{-1}\tron{\|u_0\|_{L^2_{\rho}}+\|B^{1/2}u_0\|_{L^2_{\rho}}+\|u_1\|_{L^2_{\rho}}}, \label{prop2.3eq4}
		\end{align}
		whenever the norms on the right-hand sides are finite.
	\end{proposition}
	\begin{proof}
		For $t<1$, the claim follows from the energy estimates. For $t \geq 1$, we exploit the diffusion phenomenon described in Proposition \ref{prop2.1}. Specifically, estimates \eqref{prop2.3eq3} and \eqref{prop2.3eq4} follow directly from the contractivity of the semigroup $e^{-tB}$ on $L^2_{\rho}$, while \eqref{prop2.3eq1} and \eqref{prop2.3eq2} are obtained from Proposition \ref{prop2.2}.
	\end{proof}
	\section{Proof of the main results}
	We give detailed proofs of Theorems \ref{thr1.1} and \ref{thr1.2}. We use the Banach fixed-point theorem to prove existence and uniqueness for the weakly coupled system \eqref{mainsys}. By Duhamel's principle, we write the solution to the Cauchy problem \eqref{mainsys2} in the form
	\[
	\left\{
	\begin{aligned}
		u(t,x)&=u^{\text{lin}}(t,x)+\int_{0}^{t}G_1(B,t-\tau)b(x)^{-1}|v(\tau,x)|^{p}d\tau:=u^{\text{lin}}(t,x)+u^{\text{nl}}(t,x),\\
		v(t,x)&=v^{\text{lin}}(t,x)+\int_{0}^{t}G_1(B,t-\tau)b(x)^{-1}|u(\tau,x)|^{q}d\tau:=v^{\text{lin}}(t,x)+v^{\text{nl}}(t,x),
	\end{aligned}
	\right.
	\]
	where $G_1(B,t-\tau)$ has the following expression (see \cite{Radu2011})
	\[
	G_1(B,t-\tau):=e^{-(t-\tau)/2}\frac{\sin((t-\tau)\sqrt{B-1/4})}{\sqrt{B-1/4}}.
	\]
	Let $(u_0,u_1)$ and $(v_0,v_1)$ belong to $\mathcal{A}_1$ and $\mathcal{A}_2$, respectively. Let $\mathcal{A}:=\mathcal{A}_1\times \mathcal{A}_2$ be the data space with the norm $\|\cdot\|_{\mathcal{A}}:=\|\cdot\|_{\mathcal{A}_1}+\|\cdot\|_{\mathcal{A}_2}$. 
	
	\noindent Next, we construct the solution space $X(t):=X_1(t)\times X_2(t)$ with $X_i(t):=C([0,t],\mathcal{D}(\sqrt{B}))\cap C^1([0,t],L^2_{\rho})$ for $i=1,2$. The norm of $X(t)$ is defined as follows:
	\[
	\begin{aligned}
		\|(u,v)\|_{X(t)}:=&\sup_{0\leq \tau\leq t}\left\{g_{k_{1,1}}(\tau)\|u(\tau,\cdot)\|_{L^2_{\rho}}+f_{k_{1,1}}(\tau)\|\sqrt{B}u(\tau,\cdot)\|_{L^2_{\rho}}+g_{k_{2,1}}(\tau)\|u_t(\tau,\cdot)\|_{L^2_{\rho}}\right.\\
		&\qquad\qquad\quad\left.+g_{k_{1,2}}(\tau)\|v(\tau,\cdot)\|_{L^2_{\rho}}+f_{k_{2,1}}(\tau)\|\sqrt{B}v(\tau,\cdot)\|_{L^2_{\rho}}+g_{k_{2,2}}(\tau)\|v_t(\tau,\cdot)\|_{L^2_{\rho}}\right\}.
	\end{aligned}
	\]
	where $f_{k_{i,j}}$ and $g_{k_{i,j}}$ are of the form $(1+\tau)^{l}$ with $l\geq 0$. For each $t>0$, we define the mapping $N:X(t)\to X(t)$ by
	\[
	\begin{aligned}
		N(u,v):=&\left(u^{\text{lin}}(t,x)+\int_{0}^{t}G_1(B,t-\tau)b(x)^{-1}|v(\tau,x)|^{p}d\tau\;,\right.\\
		&\qquad\qquad\left.v^{\text{lin}}(t,x)+\int_{0}^{t}G_1(B,t-\tau)b(x)^{-1}|u(\tau,x)|^{q}d\tau\right).
	\end{aligned}
	\]
	By a well-known argument in \cite{Abbicco2013}, it is sufficient to verify the pair of inequalities   
	\begin{align}
		&\|N(u,v)\|_{X(t)}\leq C_0\big(\|(u_0,u_1)\|_{\mathcal{A}_1}+\|(v_0,v_1)\|_{\mathcal{A}_2}+\|(u,v)\|^{p}_{X(t)}+\|(u,v)\|^{q}_{X(t)}\big)\label{eqNu},\\
		&\|N(u,v)-N(\overline{u},\overline{v})\|_{X(t)}\leq C_1\|(u,v)-(\overline{u},\overline{v})\|_{X(t)}\nonumber\\
		&\qquad\times\tron{\|(u,v)\|^{p-1}_{X(t)}+\|(\overline{u},\overline{v})\|^{p-1}_{X(t)}+\|(u,v)\|^{q-1}_{X(t)}+\|(\overline{u},\overline{v})\|^{q-1}_{X(t)}}.\label{eqNu-Nv}
	\end{align}
	Then, choosing $\varepsilon_1$ and $\varepsilon$ sufficiently small so that
	\[
	\max\{2C_1,C_0\}\varepsilon_1^{p-1}\leq \frac{1}{4},\quad \max\{2C_1,C_0\}\varepsilon_1^{q-1}\leq \frac{1}{4},
	\]
	and $\varepsilon\leq \varepsilon_1/(4C_0)$, we deduce from \eqref{eqNu}--\eqref{eqNu-Nv} that
	\begin{align}
		\|N(u,v)\|_{X(t)}&\leq \varepsilon_1,\\
		\|N(u,v)-N(\overline{u},\overline{v})\|_{X(t)}&\leq \frac{1}{2}\|(u,v)-(\overline{u},\overline{v})\|_{X(t)}.
	\end{align}
	Hence, $N:\mathcal{B}_{\varepsilon_1}\to \mathcal{B}_{\varepsilon_1}$ is a contraction mapping, where
	\[
	\mathcal{B}_{\varepsilon_1}:=\{(u,v)\in X(t):\|(u,v)\|_{X(t)}\leq \varepsilon_1\},
	\]
	provided that the initial data satisfy
	\[
	\|((u_0,u_1),(v_0,v_1))\|_{\mathcal{A}}\leq \varepsilon.
	\]
	By the Banach fixed-point theorem, this yields the existence of a global solution to \eqref{mainsys}. The uniqueness follows from the contraction principle.
	
	Without loss of generality, we consider the case $p\leq q$ in the proofs of Theorems \ref{thr1.1} and \ref{thr1.2}.
	\subsection{Proof of Theorem \ref{thr1.1}}
	\begin{proof}
		By condition \ref{thr1_con_critcurve}, we always have $q>1+\frac{m(2\sigma-\alpha)}{n-\alpha+\beta}$. We introduce the data space
		\[
		((u_0,u_1),(v_0,v_1))\in \mathcal{A}:=((\mathcal{D}(\sqrt{B})\cap L^m_{\rho})\times (L^2_{\rho}\cap L^m_{\rho}))^2,
		\]
		and the solution space
		\[
		X(t):=(C([0,t],\mathcal{D}(\sqrt{B}))\cap C^1([0,t],L^2_{\rho}))^2
		\]
		associated with the norm
		\[
		\begin{aligned}
			\|(u,v)\|_{X(t)}:=&\sup_{0\leq \tau\leq t}\left((1+\tau)^{\frac{n-\alpha+\beta}{2\sigma-\alpha+\beta}\tron{\frac{1}{m}-\frac{1}{2}}-\varepsilon(p)}\|u(\tau,\cdot)\|_{L^2_{\rho}}\right.\\
			&\qquad\left.+(1+\tau)^{\frac{n-\alpha+\beta}{2\sigma-\alpha+\beta}\tron{\frac{1}{m}-\frac{1}{2}}+\frac{1}{2}-\varepsilon(p)}\|\sqrt{B}u(\tau,\cdot)\|_{L^2_{\rho}}\right.\\
			&\qquad\left.+(1+\tau)^{\frac{n-\alpha+\beta}{2\sigma-\alpha+\beta}\tron{\frac{1}{m}-\frac{1}{2}}+1-\varepsilon(p)}(\log(e+\tau))^{-1}\|u_t(\tau,\cdot)\|_{L^2_{\rho}}\right.\\
			&\qquad\left.+(1+\tau)^{\frac{n-\alpha+\beta}{2\sigma-\alpha+\beta}\tron{\frac{1}{m}-\frac{1}{2}}}\|v(\tau,\cdot)\|_{L^2_{\rho}}+(1+\tau)^{\frac{n-\alpha+\beta}{2\sigma-\alpha+\beta}\tron{\frac{1}{m}-\frac{1}{2}}+\frac{1}{2}}\|\sqrt{B}v(\tau,\cdot)\|_{L^2_{\rho}}\right.\\
			&\qquad\left.+(1+\tau)^{\frac{n-\alpha+\beta}{2\sigma-\alpha+\beta}\tron{\frac{1}{m}-\frac{1}{2}}+1}(\log(e+\tau))^{-1}\|v_t(\tau,\cdot)\|_{L^2_{\rho}}\right).
		\end{aligned}
		\]
		To apply the Banach fixed-point theorem, we define the following mapping
		\[
		N: (u,v)\in X(t)\to N(u,v)\in X(t),
		\]
		where $N(u,v)$ is defined by 
		\[
		N(u,v)(t,x):=\tron{u^{\text{lin}}(t,x)+u^{\text{nl}}(t,x)\;,\;v^{\text{lin}}(t,x)+v^{\text{nl}}(t,x)}.
		\]
		Now let us verify \eqref{eqNu} and \eqref{eqNu-Nv}. Proposition \ref{prop2.3} implies the following estimate for the linear part:
		\[
		\|(u^{\text{lin}},v^{\text{lin}})\|_{X(t)}\lesssim\|(u_0,u_1)\|_{\mathcal{A}_{m,1/2,0}}+\|(v_0,v_1)\|_{\mathcal{A}_{m,1/2,0}}.
		\]
		It remains to handle the nonlinear terms. Let us choose $r_1=kp$ with $k\in\{m,2\}$, $r_2=r_3=2$, $\gamma_1=-(\beta k+\alpha-\beta)/(kp)$, $\gamma_2=0$, $\gamma_3=(\beta-\alpha)/2$, $\mu_1=0$, $\mu_2=\sigma$, and 
		\[
		\theta_p(k):=\frac{2(n-\alpha+\beta)}{2\sigma-\alpha+\beta}\tron{\frac{1}{2}-\frac{1}{kp}}+\frac{2\beta}{(2\sigma-\alpha+\beta)p}\text{ with $k\in \{m,2\}$}
		\]
		in Lemma \ref{WGN}. Due to the assumption that $\alpha+\beta<n$, we have $\gamma_1>-n/(kp)$. It is obvious that $\gamma_2,\gamma_3\in (-n/2,n/2)$. We will verify the following inequalities
		\begin{align}
			&0\leq \theta_p(k)\leq 1,\label{proofthr1.1_eq1}\\
			&0\leq \tron{1-\theta_p(k)}\gamma_3-\gamma_1\leq \theta_p(k)\sigma.\label{proofthr1.1_eq2}
		\end{align}
		The first inequality \eqref{proofthr1.1_eq1} holds for 
		\begin{equation}\label{proofthr1.1_eq3}
			\frac{2}{m}-\frac{2\beta}{n-\alpha+\beta}\leq p\leq \frac{n-\alpha-\beta}{n-2\sigma}.
		\end{equation}
		For the lower bound in \eqref{proofthr1.1_eq2}, the inequality $(1-\theta_p(k))\gamma_3-\gamma_1\geq 0$ is equivalent to
		\[
		(\alpha-\beta)(n-2\sigma)\tron{\frac{p}{2}-\frac{1}{k}}+2\sigma\beta\geq 0,
		\]
		which holds for $p$ in the range \eqref{proofthr1.1_eq3}. Solving $(1-\theta_p(k))\gamma_3-\gamma_1\leq \theta_p(k)\sigma$ leads to $p\geq 2/m$. Therefore, it is reasonable to restrict $p$ as in \eqref{thr1_con_WGN}. Consequently,
		\begin{align}
			\|b(x)^{-1}|v(\tau,\cdot)|^{p}\|_{L^{k}_{\rho}}&\lesssim \||x|^{-(\beta k+\alpha-\beta)/(kp)}|v(\tau,\cdot)|\|^{p}_{L^{kp}}\lesssim \|v(\tau,\cdot)\|^{p\theta_p(k)}_{\dot{H}^{\sigma}}\||x|^{(\beta-\alpha)/2}v(\tau,\cdot)\|^{p(1-\theta_p(k))}_{L^2}\nonumber \\
			&\lesssim \left\|\sqrt{B}v(\tau,\cdot)\right\|^{p\theta_p(k)}_{L^2_{\rho}}\|v(\tau,\cdot)\|^{p(1-\theta_p(k))}_{L^2_\rho},\label{proofthr1.1_eq4}
		\end{align}
		where we used the fact that $\|v(\tau,\cdot)\|_{\dot{H}^{\sigma}}=\left\|\sqrt{B}v(\tau,\cdot)\right\|_{L^2_{\rho}}$. Similarly, we get
		\begin{equation}\label{proofthr1.1_eq5}
			\|b(x)^{-1}|u(\tau,\cdot)|^{q}\|_{L^{k}_{\rho}}\lesssim \|\sqrt{B}u(\tau,\cdot)\|^{q\theta_q(k)}_{L^2_{\rho}}\|u(\tau,\cdot)\|^{q(1-\theta_q(k))}_{L^2_\rho},
		\end{equation}
		where 
		\[
		\theta_q(k):=\frac{2(n-\alpha+\beta)}{2\sigma-\alpha+\beta}\tron{\frac{1}{2}-\frac{1}{kq}}+\frac{2\beta}{(2\sigma-\alpha+\beta)q}\text{ with $k\in \{m,2\}$}.
		\]
		From the definition of $X(t)$ and estimates \eqref{proofthr1.1_eq4} and \eqref{proofthr1.1_eq5}, we conclude that
		\begin{equation}\label{proofthr1.1_eq6}
			\|b(x)^{-1}|v(\tau,\cdot)|^{p}\|_{L^{k}_{\rho}}\lesssim (1+\tau)^{-\frac{n-\alpha+\beta}{2\sigma-\alpha+\beta}\tron{\frac{p}{m}-\frac{1}{k}}-\frac{\beta}{2\sigma-\alpha+\beta}}\|(u,v)\|^{p}_{X(t)}
		\end{equation}
		and
		\begin{equation}\label{proofthr1.1_eq7}
			\|b(x)^{-1}|u(\tau,\cdot)|^{q}\|_{L^{k}_{\rho}}\lesssim (1+\tau)^{-\frac{n-\alpha+\beta}{2\sigma-\alpha+\beta}\tron{\frac{q}{m}-\frac{1}{k}}-\frac{\beta}{2\sigma-\alpha+\beta}+q\varepsilon(p)}\|(u,v)\|^{q}_{X(t)}.
		\end{equation}
		We now consider the supercritical case $\frac{pq-1}{q+1}>\frac{m(2\sigma-\alpha)}{n-\alpha+\beta}$. Taking $u_0=0$ and $u_1=b(x)^{-1}|v(\tau,\cdot)|^{p}$ in \eqref{eqlin1} and applying the linear estimates in Proposition \ref{prop2.3}, we obtain
		\begin{equation}\label{proofthr1.1_eq8}
			\|u^{\text{nl}}(t,\cdot)\|_{L^2_{\rho}}\lesssim\int_{0}^{t}(1+t-\tau)^{-\frac{n-\alpha+\beta}{2\sigma-\alpha+\beta}\tron{\frac{1}{m}-\frac{1}{2}}}\|b(x)^{-1}|v(\tau,\cdot)|^p\|_{L_{\rho}^m\cap L_{\rho}^2}\;d\tau. 
		\end{equation}
		The estimates in \eqref{proofthr1.1_eq6} yield 
		\begin{equation}\label{proofthr1.1_eq9}
			\begin{aligned}
				&\int_{0}^{t}(1+t-\tau)^{-\frac{n-\alpha+\beta}{2\sigma-\alpha+\beta}\tron{\frac{1}{m}-\frac{1}{2}}}\|b(x)^{-1}|v(\tau,\cdot)|^p\|_{L_{\rho}^m\cap L_{\rho}^2}\;d\tau\\
				&\lesssim \|(u,v)\|^{p}_{X(t)}\int_{0}^{t}(1+t-\tau)^{-\frac{n-\alpha+\beta}{2\sigma-\alpha+\beta}\tron{\frac{1}{m}-\frac{1}{2}}}(1+\tau)^{-\frac{n-\alpha+\beta}{m(2\sigma-\alpha+\beta)}(p-1)-\frac{\beta}{2\sigma-\alpha+\beta}}\;d\tau.
			\end{aligned}
		\end{equation}
		The condition $n\leq 2m(2\sigma-\alpha+\beta)/(2-m)+\alpha-\beta$ implies that
		\begin{equation}\label{proofthr1.1_eq10}
			\frac{n-\alpha+\beta}{2\sigma-\alpha+\beta}\tron{\frac{1}{m}-\frac{1}{2}}\leq 1.
		\end{equation}
		Using \eqref{proofthr1.1_eq10} and Lemma \ref{lem2.6}, we obtain
		
		\begin{align}
			&\int_{0}^{t}(1+t-\tau)^{-\frac{n-\alpha+\beta}{2\sigma-\alpha+\beta}\tron{\frac{1}{m}-\frac{1}{2}}}(1+\tau)^{-\frac{n-\alpha+\beta}{m(2\sigma-\alpha+\beta)}(p-1)-\frac{\beta}{2\sigma-\alpha+\beta}}\;d\tau\nonumber\\ 
			&\qquad\lesssim 
			\left\{
			\begin{aligned}
				&(1+t)^{-\frac{n-\alpha+\beta}{2\sigma-\alpha+\beta}\tron{\frac{1}{m}-\frac{1}{2}}}&\text{ if }p>1+\frac{m(2\sigma-\alpha)}{n-\alpha+\beta},\\
				&(1+t)^{-\frac{n-\alpha+\beta}{2\sigma-\alpha+\beta}\tron{\frac{1}{m}-\frac{1}{2}}}\log(e+t)&\text{ if }p=1+\frac{m(2\sigma-\alpha)}{n-\alpha+\beta},\\
				&(1+t)^{-\frac{n-\alpha+\beta}{2\sigma-\alpha+\beta}\tron{\frac{1}{m}-\frac{1}{2}}+1-\frac{n-\alpha+\beta}{m(2\sigma-\alpha+\beta)}(p-1)-\frac{\beta}{2\sigma-\alpha+\beta}}&\text{ if }p<1+\frac{m(2\sigma-\alpha)}{n-\alpha+\beta}
			\end{aligned}
			\right.\nonumber\\
			&\qquad\lesssim (1+t)^{-\frac{n-\alpha+\beta}{2\sigma-\alpha+\beta}\tron{\frac{1}{m}-\frac{1}{2}}+\varepsilon(p)}.\label{proofthr1.1_eq11}
		\end{align}
		Combining \eqref{proofthr1.1_eq9} and \eqref{proofthr1.1_eq11}, we conclude
		\begin{equation}\label{proofthr1.1_eq12}
			(1+t)^{\frac{n-\alpha+\beta}{2\sigma-\alpha+\beta}\tron{\frac{1}{m}-\frac{1}{2}}-\varepsilon(p)}\|u^{\text{nl}}(t,\cdot)\|_{L^2_{\rho}}\lesssim \|(u,v)\|^{p}_{X(t)}. 
		\end{equation}
		On the other hand, using Proposition \ref{prop2.3} again, we have the following chain of inequalities:
		\[
		\begin{aligned}
			&\|\sqrt{B}u^{\text{nl}}(t,\cdot)\|_{L_{\rho}^2}\lesssim \int_{0}^{t/2}(1+t-\tau)^{-\frac{n-\alpha+\beta}{2\sigma-\alpha+\beta}\tron{\frac{1}{m}-\frac{1}{2}}-\frac{1}{2}}\|b(x)^{-1}|v(\tau,\cdot)|^p\|_{L_{\rho}^{m}\cap L_{\rho}^2}\;d\tau\\
			&\quad +\int_{t/2}^{t}(1+t-\tau)^{-\frac{1}{2}}\|b(x)^{-1}|v(\tau,\cdot)|^p\|_{L_{\rho}^2}\;d\tau\\
			&\lesssim \|(u,v)\|^{p}_{X(t)}\int_{0}^{t/2}(1+t-\tau)^{-\frac{n-\alpha+\beta}{2\sigma-\alpha+\beta}\tron{\frac{1}{m}-\frac{1}{2}}-\frac{1}{2}}(1+\tau)^{-\frac{n-\alpha+\beta}{m(2\sigma-\alpha+\beta)}(p-1)-\frac{\beta}{2\sigma-\alpha+\beta}}\;d\tau\\
			&\quad +\|(u,v)\|^{p}_{X(t)}\int_{t/2}^{t}(1+t-\tau)^{-\frac{1}{2}}(1+\tau)^{-\frac{n-\alpha+\beta}{2\sigma-\alpha+\beta}\tron{\frac{p}{m}-\frac{1}{2}}-\frac{\beta}{2\sigma-\alpha+\beta}}\;d\tau\\
			&\lesssim \|(u,v)\|^{p}_{X(t)}(1+t)^{-\frac{n-\alpha+\beta}{2\sigma-\alpha+\beta}\tron{\frac{1}{m}-\frac{1}{2}}-\frac{1}{2}}\int_{0}^{t/2}(1+\tau)^{-\frac{n-\alpha+\beta}{m(2\sigma-\alpha+\beta)}(p-1)-\frac{\beta}{2\sigma-\alpha+\beta}}\;d\tau\\
			&\quad +\|(u,v)\|^{p}_{X(t)}(1+t)^{-\frac{n-\alpha+\beta}{2\sigma-\alpha+\beta}\tron{\frac{p}{m}-\frac{1}{2}}-\frac{\beta}{2\sigma-\alpha+\beta}}\int_{t/2}^{t}(1+t-\tau)^{-\frac{1}{2}}\;d\tau\\
			&\lesssim (1+t)^{-\frac{n-\alpha+\beta}{2\sigma-\alpha+\beta}\tron{\frac{1}{m}-\frac{1}{2}}-\frac{1}{2}+\varepsilon(p)}\|(u,v)\|^p_{X(t)}.
		\end{aligned}
		\]
		Hence, 
		\begin{equation}\label{proofthr1.1_eq13}
			(1+t)^{\frac{n-\alpha+\beta}{2\sigma-\alpha+\beta}\tron{\frac{1}{m}-\frac{1}{2}}+\frac{1}{2}-\varepsilon(p)}\|\sqrt{B}u^{\text{nl}}(t,\cdot)\|_{L_{\rho}^2}\lesssim \|(u,v)\|^{p}_{X(t)}.
		\end{equation}
		Analogously,
		\begin{equation}\label{proofthr1.1_eq14}
			(1+t)^{\frac{n-\alpha+\beta}{2\sigma-\alpha+\beta}\tron{\frac{1}{m}-\frac{1}{2}}+1-\varepsilon(p)}(\log(e+t))^{-1}\|u^{\text{nl}}_t(t,\cdot)\|_{L^2_{\rho}}\lesssim \|(u,v)\|^{p}_{X(t)}. 
		\end{equation}
		To establish the estimates for $v^{\text{nl}}$, we repeat the above steps to arrive at
		\begin{equation}\label{proofthr1.1_eq15}
			\begin{aligned}
				&\|v^{\text{nl}}(t,\cdot)\|_{L^2_{\rho}}\lesssim \|(u,v)\|^{q}_{X(t)}\\
				&\quad\times \int_{0}^{t}(1+t-\tau)^{-\frac{n-\alpha+\beta}{2\sigma-\alpha+\beta}\tron{\frac{1}{m}-\frac{1}{2}}}(1+\tau)^{-\frac{n-\alpha+\beta}{m(2\sigma-\alpha+\beta)}(q-1)-\frac{\beta}{2\sigma-\alpha+\beta}+q\varepsilon(p)}\;d\tau.
			\end{aligned}
		\end{equation}
		Since $q>1+m(2\sigma-\alpha)/(n-\alpha+\beta)$ and assumption \eqref{thr1_con_critcurve} holds, we have
		\[
		-\frac{n-\alpha+\beta}{m(2\sigma-\alpha+\beta)}(q-1)-\frac{\beta}{2\sigma-\alpha+\beta}+q\varepsilon(p)<-1.
		\]
		Therefore, we can use Lemma \ref{lem2.6} to prove that 
		\begin{equation}\label{proofthr1.1_eq16}
			\|v^{\text{nl}}(t,\cdot)\|_{L^2_{\rho}}\lesssim (1+t)^{-\frac{n-\alpha+\beta}{2\sigma-\alpha+\beta}\tron{\frac{1}{m}-\frac{1}{2}}}\|(u,v)\|^{q}_{X(t)}. 
		\end{equation}
		Similarly, we get
		\begin{equation}\label{proofthr1.1_eq17}
			\|\sqrt{B}v^{\text{nl}}(t,\cdot)\|_{L_{\rho}^2}\lesssim (1+t)^{-\frac{n-\alpha+\beta}{2\sigma-\alpha+\beta}\tron{\frac{1}{m}-\frac{1}{2}}-\frac{1}{2}}\|(u,v)\|^q_{X(t)}
		\end{equation}
		and
		\begin{equation}\label{proofthr1.1_eq18}
			\|v_t^{\text{nl}}(t,\cdot)\|_{L_{\rho}^2}\lesssim (1+t)^{-\frac{n-\alpha+\beta}{2\sigma-\alpha+\beta}\tron{\frac{1}{m}-\frac{1}{2}}-1}\log(e+t)\|(u,v)\|^q_{X(t)}.
		\end{equation}
		The estimates \eqref{proofthr1.1_eq12}--\eqref{proofthr1.1_eq18} imply \eqref{eqNu}. The same argument proves \eqref{eqNu-Nv} by applying the mean value theorem to obtain the following bounds on the differences of the nonlinearities
		\[
		\begin{aligned}
			&\left||v(t,x)|^{p}-|\overline{v}(t,x)|^{p}\right|\lesssim |v(t,x)-\overline{v}(t,x)|\tron{|v(t,x)|^{p-1}+|\overline{v}(t,x)|^{p-1}},\\
			&\left||u(t,x)|^{q}-|\overline{u}(t,x)|^{q}\right|\lesssim |u(t,x)-\overline{u}(t,x)|\tron{|u(t,x)|^{q-1}+|\overline{u}(t,x)|^{q-1}}.
		\end{aligned}
		\]
		We complete the proof in the supercritical case.
	\end{proof}
	\begin{proof}[Proof of Theorem \ref{thr1.2}] 
		We choose $m_1\in (1,m)$ such that
		\[
		\frac{2}{m_1}\leq p,q\leq \frac{n-\alpha-\beta}{n-2\sigma}.
		\]
		It follows from the proof of Theorem \ref{thr1.1} that
		\begin{align}
			&\|v^{\text{nl}}(t,\cdot)\|_{L^2_{\rho}}\nonumber\\
			&\lesssim \|(u,v)\|^{q}_{X(t)}\int_{0}^{t}(1+t-\tau)^{-\frac{n-\alpha+\beta}{2\sigma-\alpha+\beta}\tron{\frac{1}{m_1}-\frac{1}{2}}}(1+\tau)^{-\frac{n-\alpha+\beta}{2\sigma-\alpha+\beta}\tron{\frac{q}{m}-\frac{1}{m_1}}-\frac{\beta}{2\sigma-\alpha+\beta}+q\varepsilon(p)}\;d\tau.\label{proofthr1.2_eq1}
		\end{align}
		By \eqref{thr1.2_critcurve} and $p\leq q$, we have
		\[
		p-1\leq\frac{pq-1}{q+1}=\frac{m(2\sigma-\alpha)}{n-\alpha+\beta}.
		\]
		Using $2/m_1\leq p$, we obtain
		\[
		\frac{n-\alpha+\beta}{2\sigma-\alpha+\beta}
		\left(\frac{1}{m_1}-\frac{1}{2}\right)
		\leq \frac{n-\alpha+\beta}{2\sigma-\alpha+\beta}\cdot\frac{p-1}{2}\leq \frac{m(2\sigma-\alpha)}{2(2\sigma-\alpha+\beta)}<1.
		\]
		The condition \eqref{thr1.2_critcurve} also reduces the exponent of $(1+\tau)$ in \eqref{proofthr1.2_eq1} to 
		\[
		-1+\frac{n-\alpha+\beta}{2\sigma-\alpha+\beta}\tron{\frac{1}{m_1}-\frac{1}{m}}.
		\]
		Since $m_1<m$, the two decay exponents in \eqref{proofthr1.2_eq1} are less than $1$. Applying Lemma \ref{lem2.6}, we deduce that
		\begin{align}
			\|v^{\text{nl}}(t,\cdot)\|_{L^2_{\rho}}&\lesssim \|(u,v)\|^{q}_{X(t)}\int_{0}^{t}(1+t-\tau)^{-\frac{n-\alpha+\beta}{2\sigma-\alpha+\beta}\tron{\frac{1}{m_1}-\frac{1}{2}}}(1+\tau)^{-\frac{n-\alpha+\beta}{2\sigma-\alpha+\beta}\tron{\frac{1}{m}-\frac{1}{m_1}}-1}\;d\tau\nonumber\\
			&\lesssim \|(u,v)\|^{q}_{X(t)}(1+t)^{-\frac{n-\alpha+\beta}{2\sigma-\alpha+\beta}\tron{\frac{1}{m}-\frac{1}{2}}}\label{proofthr1.2_eq2}.
		\end{align}
		\noindent The term $\|\sqrt{B}v^{\text{nl}}(t,\cdot)\|_{L_{\rho}^2}$ can be estimated as follows:
		\begin{align}
			&\|\sqrt{B}v^{\text{nl}}(t,\cdot)\|_{L_{\rho}^2}\nonumber\\
			&\lesssim \|(u,v)\|^{q}_{X(t)}\int_{0}^{t/2}(1+t-\tau)^{-\frac{n-\alpha+\beta}{2\sigma-\alpha+\beta}\tron{\frac{1}{m_1}-\frac{1}{2}}-\frac{1}{2}}(1+\tau)^{-\frac{n-\alpha+\beta}{2\sigma-\alpha+\beta}\tron{\frac{q}{m}-\frac{1}{m_1}}-\frac{\beta}{2\sigma-\alpha+\beta}+q\varepsilon(p)}\;d\tau\nonumber\\
			&\qquad\quad +\|(u,v)\|^{q}_{X(t)}\int_{t/2}^{t}(1+t-\tau)^{-\frac{1}{2}}(1+\tau)^{-\frac{n-\alpha+\beta}{(2\sigma-\alpha+\beta)}\tron{\frac{q}{m}-\frac{1}{2}}-\frac{\beta}{2\sigma-\alpha+\beta}+q\varepsilon(p)}\;d\tau\nonumber\\
			&\lesssim \|(u,v)\|^{q}_{X(t)}(1+t)^{-\frac{n-\alpha+\beta}{2\sigma-\alpha+\beta}\tron{\frac{1}{m_1}-\frac{1}{2}}-\frac{1}{2}}\int_{0}^{t/2}(1+\tau)^{-1+\frac{n-\alpha+\beta}{2\sigma-\alpha+\beta}\tron{\frac{1}{m_1}-\frac{1}{m}}}\;d\tau\nonumber\\
			&\qquad\quad +\|(u,v)\|^{q}_{X(t)}(1+t)^{-1-\frac{n-\alpha+\beta}{2\sigma-\alpha+\beta}\tron{\frac{1}{m}-\frac{1}{2}}}\int_{t/2}^{t}(1+t-\tau)^{-\frac{1}{2}}\;d\tau\nonumber\\
			&\lesssim (1+t)^{-\frac{n-\alpha+\beta}{2\sigma-\alpha+\beta}\tron{\frac{1}{m}-\frac{1}{2}}-\frac{1}{2}}\|(u,v)\|^q_{X(t)}.\label{proofthr1.2_eq3}
		\end{align}
		Analogously,
		\begin{equation}\label{proofthr1.2_eq4}
			\|v_t^{\text{nl}}(t,\cdot)\|_{L^2_{\rho}}\lesssim (1+t)^{-\frac{n-\alpha+\beta}{2\sigma-\alpha+\beta}\tron{\frac{1}{m}-\frac{1}{2}}-1}\log(1+t)\|(u,v)\|^q_{X(t)}. 
		\end{equation}
		For $p<q$, the estimates for $u^{\text{nl}}$ follow as in the proof of Theorem \ref{thr1.1}, since $p<1+m(2\sigma-\alpha)/(n-\alpha+\beta)$. For $p=q$, the same choice of $m_1$ gives the corresponding estimates for $u^{\text{nl}}$. Therefore, we obtain \eqref{eqNu}. The estimate \eqref{eqNu-Nv} follows by the same argument. We complete the proof.
	\end{proof}
	\section{Blow-up results}\label{sec4}
	For $0<\sigma<1$, the nonlocality of $(-\Delta)^\sigma$ and the growth of the weight $b(x)\sim |x|^\beta$, with $\beta>0$, make it difficult to control the spatial variable, which is far from the origin, in the blow-up argument. Both standard compactly supported test functions and the modified test function $\varphi(x)=(1+|x|^2)^{-s}$ are insufficient to obtain the required weighted estimates over the full range of exponents considered here. We therefore construct a new test function by adding an extra term involving $F$, which solves the problem \eqref{ODE_F}. For $\sigma=1$, the locality of the Laplacian allows us to use a compactly supported test function. The proofs of Theorems \ref{thr4.1} and \ref{thr4.2} show how this distinction determines the choice of test function.
	\subsection{Construction of the test functions}\label{sec4.1}
	Let $R\geq 1$ and let $K>2$ be a sufficiently large integer. We set
	\[
	\tilde{x}=R^{-1}x,\qquad \tilde{t}=R^{\alpha-\beta-2\sigma}t,\qquad
	\eta_R(t)=\eta(\tilde{t}),\qquad
	\eta(t)=
	\begin{cases}
		(1-t)^K, & 0\leq t\leq 1,\\
		0, & t>1.
	\end{cases}
	\]
	We consider the cases $0<\sigma<1$ and $\sigma=1$.\medskip 
	
	\noindent\textbf{The case $0<\sigma<1$.}
	We introduce the functions $\varphi_0=\varphi(x)$ and $\varphi_1=\varphi_1(x)$ as follows.
	\begin{enumerate}[1.]
		\item $\varphi_0(x):=(1+|x|^2)^{-M}$, where $M$ is a sufficiently large positive constant.\medskip
		\item $\varphi_1(x):=c^{-1}_{\infty}\chi(|x|)|x|^{-n-2\sigma+\alpha-\beta}$ with the smooth cutoff function $\chi(s):[0,\infty)\to [0,1]$ defined by 
		\[
		\chi(s)=
		\left\{
		\begin{aligned}
			&0 &&\text{if } s\in [0,1],\\
			&\text{increasing} &&\text{if }s\in [1,2],\\
			&1 &&\text{if } s\in [2,\infty).
		\end{aligned}
		\right.
		\]
	\end{enumerate}
	We define
	\[
	\varphi_{0,R}(x):=\varphi_0(\tilde{x}),\qquad \varphi_{1,R}(x):=\varphi_1(\tilde{x}).
	\]
	Next, we find a function $F=F(\tilde{t})$ satisfying the following ODE system:
	\begin{equation}\label{ODE_F}
		\left\{
		\begin{aligned}
			&R^{-2\sigma+\alpha-\beta}F''(\tilde{t})-F'(\tilde{t})=c_{n,\sigma}(M_0\eta(\tilde{t})+M_1F(\tilde{t})),\qquad \tilde{t}\in [0,1],\\
			&F(1)=F'(1)=0,
		\end{aligned}
		\right.
	\end{equation}
	where 
	\[
	M_i:=\int_{\R^n}\varphi_i(x)dx.
	\]
	Dividing \eqref{ODE_F} by $R^{-2\sigma+\alpha-\beta}$, we get
	\[
	F''(\tilde{t})-R^{2\sigma-\alpha+\beta}F'(\tilde{t})-c_{n,\sigma}M_1 R^{2\sigma-\alpha+\beta}F(\tilde{t})=c_{n,\sigma}M_0 R^{2\sigma-\alpha+\beta}\eta(\tilde{t}).
	\]
	The roots of the characteristic equation are
	\[
	\lambda_\pm=\frac{R^{2\sigma-\alpha+\beta}}{2}\left(1\pm\sqrt{1+4c_{n,\sigma}M_1R^{-2\sigma+\alpha-\beta}}\right).
	\]
	Using the conditions $F(1)=F'(1)=0$, we obtain the following formula for $F(\tilde{t})$:
	\begin{align*}
		F(\tilde{t})&=c_{n,\sigma}M_0 R^{2\sigma-\alpha+\beta}\int_{\tilde{t}}^1\int_\tau^1e^{-\lambda_-(\tau-\tilde{t})}e^{-\lambda_+(s-\tau)}\eta(s)\,ds\,d\tau\\
		&=c_{n,\sigma}M_0 R^{2\sigma-\alpha+\beta}\int_{\tilde{t}}^1 \eta(s)\left[\int_{\tilde{t}}^s e^{-\lambda_-(\tau-\tilde{t})}e^{-\lambda_+(s-\tau)}\,d\tau\right]ds.
	\end{align*}
	The second integral can be computed explicitly
	\begin{align*}
		\int_{\tilde{t}}^s e^{-\lambda_-(\tau-\tilde{t})}e^{-\lambda_+(s-\tau)}\,d\tau=e^{-\lambda_+(s-\tilde{t})}\int_{\tilde{t}}^s e^{(\lambda_+-\lambda_-)(\tau-\tilde{t})}\,d\tau=\frac{e^{-\lambda_-(s-\tilde{t})}-e^{-\lambda_+(s-\tilde{t})}}{\lambda_+-\lambda_-}.
	\end{align*}
	Hence, for $0\leq \tilde{t}\leq 1$, we have
	\begin{equation}\label{formula_F}
		F(\tilde{t})=\frac{c_{n,\sigma}M_0 R^{2\sigma-\alpha+\beta}}{\lambda_+-\lambda_-} \int_{\tilde{t}}^1\Bigl(e^{-\lambda_-(s-\tilde{t})}-e^{-\lambda_+(s-\tilde{t})}\Bigr)\eta(s)\,ds,
	\end{equation}
	and $F(\tilde{t})=0$ for $\tilde{t}\in [1,\infty)$. Let $F_R(t):=F(\tilde{t})$. We now define the test function as 
	\[
	\phi_R(t, x):=\eta_R(t)\varphi_{0,R}(x)+F_R(t)\varphi_{1,R}(x).
	\]
	For $0<t<R^{2\sigma-\alpha+\beta}$, a direct differentiation gives
	\begin{align*}
		\partial_t\phi_R(t,x)=-K R^{\alpha-\beta-2\sigma}
		(1-R^{\alpha-\beta-2\sigma}t)^{K-1}\varphi_{0,R}(x)+R^{\alpha-\beta-2\sigma}
		F'(\tilde{t})\varphi_{1,R}(x)
	\end{align*}
	and
	\begin{align*}
		\partial_t^2\phi_R(t,x)=K(K-1)R^{2(\alpha-\beta-2\sigma)}(1-R^{\alpha-\beta-2\sigma}t)^{K-2}\varphi_{0,R}(x)+R^{2(\alpha-\beta-2\sigma)}F''(\tilde{t})\varphi_{1,R}(x).
	\end{align*}
	It follows from \eqref{ODE_F} that
	\begin{equation}\label{act_of_test_derivative_t}
		\begin{aligned}
			\rho(x)(\partial_t^2-\partial_t)\phi_R(t,x)=&K(K-1)R^{2(\alpha-\beta-2\sigma)}\rho(x)\varphi_{0,R}(x)(1-R^{\alpha-\beta-2\sigma}t)^{K-2}\\
			&+KR^{\alpha-\beta-2\sigma}\rho(x)\varphi_{0,R}(x)(1-R^{\alpha-\beta-2\sigma}t)^{K-1}\\
			&+c_{n,\sigma}R^{\alpha-\beta-2\sigma}\rho(x)\varphi_{1,R}(x)\Big[M_0\eta_R(t)+M_1F_R(t)\Big].
		\end{aligned}
	\end{equation}
	On the other hand, using Lemma \ref{lem4.1}, we obtain
	\begin{align*}
		(-\Delta)^\sigma\phi_R(t,x)=R^{-2\sigma}\eta_R(t)
		\big[(-\Delta)^\sigma\varphi_0\big](R^{-1}x)+R^{-2\sigma}F_R(t)
		\big[(-\Delta)^\sigma\varphi_1\big](R^{-1}x).
	\end{align*}
	Choose $\beta<\delta<2\sigma-\alpha+\beta$, which is possible since $\alpha<2\sigma$. In particular, under $0\leq\beta\leq\alpha$ and $0<\sigma<1$, we have $\delta<2\sigma<2$. We choose $M$ so that $2M\geq n+2\sigma-\alpha+\beta+\delta$. For $i=0,1$, we write
	\[
	(-\Delta)^\sigma\varphi_i(x)
	=c_{n,\sigma}p.v.\int_{\mathbb R^n}
	\frac{\varphi_i(x)-\varphi_i(z)}{|x-z|^{n+2\sigma}}\,dz.
	\]
	For $|x|\geq 4$ and $|x-y|\leq |x|/2$, differentiating $(1+|y|^2)^{-M}$ and $c_\infty^{-1}|y|^{-n-2\sigma+\alpha-\beta}$
	gives
	\[
	|D^2\varphi_i(y)|\lesssim |x|^{-n-2\sigma+\alpha-\beta-2}.
	\]
	Using Taylor's expansion at $x$ with a second-order remainder on the domain $\{|x-y|<|x|/2\}$, we get
	\begin{align*}
		\left|p.v.\int_{|x-y|<|x|/2}
		\frac{\varphi_i(x)-\varphi_i(y)}{|x-y|^{n+2\sigma}}\,dy\right|&\lesssim |x|^{-n-2\sigma+\alpha-\beta-2}
		\int_{|x-y|<|x|/2}|x-y|^{2-n-2\sigma}\,dy\\
		&\lesssim |x|^{-n-4\sigma+\alpha-\beta}.
	\end{align*}
	For $|x|\geq 4$, the triangle inequality gives
	$|x-y|\geq |x|/2$ whenever $|y|\leq |x|/2$. Hence,
	\begin{align*}
		\int_{|x-y|\geq |x|/2}
		\frac{\varphi_i(x)-\varphi_i(y)}{|x-y|^{n+2\sigma}}\,dy&=
		\varphi_i(x)\int_{|x-y|\geq |x|/2}
		\frac{dy}{|x-y|^{n+2\sigma}}
		-\int_{\substack{|x-y|\geq |x|/2\\ |y|>|x|/2}}
		\frac{\varphi_i(y)}{|x-y|^{n+2\sigma}}\,dy\\
		&\qquad\qquad -\int_{|y|\leq |x|/2}
		\frac{\varphi_i(y)}{|x-y|^{n+2\sigma}}\,dy\\
		&:=B_1+B_2+B_3.
	\end{align*}
	By the definitions of $\varphi_0$, $\varphi_1$, and
	the choice of $M$, we have
	$|\varphi_i(y)|\lesssim |y|^{-n-2\sigma+\alpha-\beta}$ for $|y|\geq 2$, $i=0,1$. Using polar coordinates centered at $x$, we obtain
	\begin{equation}\label{es_B1}
		|B_1|\lesssim |x|^{-n-2\sigma+\alpha-\beta}
		\int_{|x|/2}^{\infty}s^{-1-2\sigma}\,ds\lesssim |x|^{-n-4\sigma+\alpha-\beta}.
	\end{equation}
	On $\{|x-y|\geq |x|/2\}$, we also have
	$|x-y|^{-n-2\sigma}\lesssim |x|^{-n-2\sigma}$.
	Therefore, we obtain the estimate
	\begin{equation}\label{es_B2}
		|B_2|\lesssim |x|^{-n-2\sigma}
		\int_{|y|>|x|/2}|\varphi_i(y)|\,dy\lesssim |x|^{-n-2\sigma}
		\int_{|x|/2}^{\infty}s^{-1-2\sigma+\alpha-\beta}\,ds\lesssim |x|^{-n-4\sigma+\alpha-\beta},
	\end{equation}
	where the last integral converges because
	$2\sigma-\alpha+\beta>0$. For $|y|\leq |x|/2$, Taylor's expansion at $y=0$ gives
	\begin{equation}\label{es_Taylor}
		\frac{1}{|x-y|^{n+2\sigma}}=|x|^{-n-2\sigma}+(n+2\sigma)\frac{x\cdot y}{|x|^{n+2\sigma+2}}+\mathcal{O}\big(|x|^{-n-2\sigma-2}|y|^2\big).
	\end{equation}
	We multiply both sides of \eqref{es_Taylor} by $\varphi_i(y)$ and integrate over $\{|y|\leq |x|/2\}$ to obtain
	\begin{align*}
		\int_{|y|\leq |x|/2}\frac{\varphi_i(y)}{|x-y|^{n+2\sigma}}\,dy
		&=|x|^{-n-2\sigma}
		\int_{|y|\leq |x|/2}\varphi_i(y)\,dy+\frac{n+2\sigma}{|x|^{n+2\sigma+2}}\,
		x\cdot\int_{|y|\leq |x|/2}y\,\varphi_i(y)\,dy \\
		&\quad+\mathcal{O}\left(
		|x|^{-n-2\sigma-2}
		\int_{|y|\leq |x|/2}|y|^2|\varphi_i(y)|\,dy
		\right)\\
		&:=C_1+C_2+C_3.
	\end{align*}
	Since $\varphi_i$ is radial, we have $\varphi_i(-y)=\varphi_i(y)$. Changing variables $y=-z$, we obtain
	\[
	\int_{|y|\leq |x|/2} y\varphi_i(y)\,dy
	=-\int_{|z|\leq |x|/2} z\varphi_i(-z)\,dz
	=-\int_{|z|\leq |x|/2} z\varphi_i(z)\,dz.
	\]
	Thus, the integral vanishes and $C_2=0$. Since $0<\delta<2\sigma-\alpha+\beta\leq 2\sigma<2$, for $|y|\leq |x|/2$ we have
	\[
	|x|^{-n-2\sigma-2}|y|^2
	=|x|^{-n-2\sigma-\delta}|y|^\delta
	\left(\frac{|y|}{|x|}\right)^{2-\delta}
	\leq |x|^{-n-2\sigma-\delta}|y|^\delta.
	\]
	Therefore, the Taylor remainder is bounded by
	\[
	\begin{aligned}
		|C_3|&\leq C|x|^{-n-2\sigma-2}
		\int_{|y|\leq |x|/2}|y|^2|\varphi_i(y)|\,dy
		\leq C|x|^{-n-2\sigma-\delta}
		\int_{|y|\leq |x|/2}|y|^\delta|\varphi_i(y)|\,dy\\
		&\leq C|x|^{-n-2\sigma-\delta}
		\left(
		\int_{|y|\leq 2}|y|^\delta|\varphi_i(y)|\,dy
		+\int_{|y|>2}|y|^\delta|\varphi_i(y)|\,dy
		\right).
	\end{aligned}
	\]
	The integral over $|y|\leq 2$ is finite because $\varphi_i$ is bounded and $\delta>0$. Moreover, using $|\varphi_i(y)|\lesssim |y|^{-n-2\sigma+\alpha-\beta}$ for
	$|y|\geq 2$, we obtain the following bound for the second integral
	\begin{align*}
		\int_{|y|\geq 2}|y|^\delta|\varphi_i(y)|\,dy\lesssim \int_2^\infty s^\delta s^{-n-2\sigma+\alpha-\beta}s^{n-1}\,ds=\int_2^\infty s^{-1-(2\sigma-\alpha+\beta-\delta)}\,ds<\infty,
	\end{align*}
	provided that $\delta<2\sigma-\alpha+\beta$. It remains to estimate $C_1$. We use the expression 
	\begin{align*}
		C_1=M_i|x|^{-n-2\sigma}-|x|^{-n-2\sigma}\int_{|y|>|x|/2}\varphi_i(y)\,dy.
	\end{align*}
	By the decay of $\varphi_i$, the last term is bounded by
	\begin{align*}
		C|x|^{-n-2\sigma}\int_{|y|>|x|/2}|\varphi_i(y)|\,dy
		\lesssim |x|^{-n-2\sigma}\int_{|x|/2}^{\infty}s^{-1-2\sigma+\alpha-\beta}\,ds\lesssim |x|^{-n-4\sigma+\alpha-\beta}.
	\end{align*}
	Since $\delta<2\sigma-\alpha+\beta$, for $|x|\geq 1$ we have $|x|^{-n-4\sigma+\alpha-\beta}
	\leq |x|^{-n-2\sigma-\delta}$. Therefore, 
	\[
	C_1=M_i|x|^{-n-2\sigma}+\mathcal{O}\bigl(|x|^{-n-2\sigma-\delta}\bigr),
	\]
	and this expansion, together with the estimate for $C_3$, yields
	\begin{equation}\label{es_B3}
		B_3=-M_i|x|^{-n-2\sigma}+\mathcal{O}\bigl(|x|^{-n-2\sigma-\delta}\bigr).
	\end{equation}
	From the estimates \eqref{es_B1}, \eqref{es_B2} and \eqref{es_B3}, we get
	\begin{equation}\label{es_fractional_Lap_test}
		(-\Delta)^\sigma\varphi_i(x)
		=-c_{n,\sigma}M_i|x|^{-n-2\sigma}
		+\mathcal{O}\bigl(|x|^{-n-2\sigma-\delta}\bigr),
		\qquad i=0,1.
	\end{equation}
	Combining \eqref{act_of_test_derivative_t} and \eqref{es_fractional_Lap_test}, we arrive at
	\begin{align}
		[\rho(x)(\partial^2_t-\partial_t)+(-\Delta)^{\sigma}]\phi_R(t,x)&= K(K-1)R^{2(\alpha-\beta-2\sigma)}
		\rho(x)\varphi_{0,R}(x)
		\bigl(1-R^{\alpha-\beta-2\sigma}t\bigr)^{K-2}\nonumber\\
		&+ KR^{\alpha-\beta-2\sigma}
		\rho(x)\varphi_{0,R}(x)
		\bigl(1-R^{\alpha-\beta-2\sigma}t\bigr)^{K-1}\nonumber\\
		& + R^{-2\sigma}\eta_R(t)
		\Bigl[
		[(-\Delta)^\sigma\varphi_0](R^{-1}x)
		+c_{n,\sigma}M_0R^{\alpha-\beta}\rho(x)\varphi_{1,R}(x)
		\Bigr]\nonumber\\
		&+ R^{-2\sigma}F_R(t)
		\Bigl[
		[(-\Delta)^\sigma\varphi_1](R^{-1}x)
		+c_{n,\sigma}M_1R^{\alpha-\beta}\rho(x)\varphi_{1,R}(x)
		\Bigr]\nonumber\\
		&:=A_1+A_2+A_3+A_4.\label{es_A1234}
	\end{align}
	From $\rho(x)=c_\infty |x|^{-\alpha+\beta}(1+O(|x|^{-2\sigma}))$ as $|x|\to\infty$, it follows that, for $|R^{-1}x|$ sufficiently large, we have
	\begin{equation}\label{es_rho_varphi}
		R^{\alpha-\beta}\rho(x)\varphi_{1,R}(x)=|R^{-1}x|^{-n-2\sigma}\big(1+\mathcal{O}\big(|x|^{-2\sigma}\big)\big)=|R^{-1}x|^{-n-2\sigma}+\mathcal{O}\big(|R^{-1}x|^{-n-2\sigma-\delta}\big)
	\end{equation}
	uniformly for $R\geq 1$. We deduce from \eqref{es_fractional_Lap_test} and \eqref{es_rho_varphi} that
	\[
	\begin{aligned}
		\big[(-\Delta)^\sigma\varphi_i\big](R^{-1}x)+c_{n,\sigma}M_i R^{\alpha-\beta}\rho(x)\varphi_{1,R}(x)=O\big(|R^{-1}x|^{-n-2\sigma-\delta}\big),\qquad i=0,1.
	\end{aligned}
	\]
	Therefore, we obtain
	\begin{equation}\label{es_A_3A_4}
		|A_3+A_4|\lesssim R^{-2\sigma}|R^{-1}x|^{-n-2\sigma-\delta}\big(\eta_R(t)+F_R(t)\big).
	\end{equation}
	To estimate $A_1$ and $A_2$, we choose $M$ large enough that
	\[
	R^{\alpha-\beta}\rho(x)\varphi_{0,R}(x)
	\lesssim |R^{-1}x|^{-2M-\alpha+\beta}
	\leq |R^{-1}x|^{-n-2\sigma-\delta}
	\]
	for $|R^{-1}x|$ sufficiently large. Hence, 
	\begin{equation}\label{es_A_1A_2}
		|A_1+A_2|\lesssim R^{-2\sigma}|R^{-1}x|^{-n-2\sigma-\delta}\tron{\bigl(1-R^{\alpha-\beta-2\sigma}t\bigr)^{K-2}+\bigl(1-R^{\alpha-\beta-2\sigma}t\bigr)^{K-1}}.
	\end{equation}
	We now establish the estimate for $F_R$. We first recall the explicit formula \eqref{formula_F} for $F(\tilde{t})$ on $0\leq \tilde{t}\leq 1$. Since $2\sigma-\alpha+\beta>0$ and $R\geq 1$, we have
	\[
	\lambda_+-\lambda_-=R^{2\sigma-\alpha+\beta}\sqrt{1+4c_{n,\sigma}M_1R^{-2\sigma+\alpha-\beta}}\geq 1
	\]
	and
	\[
	0\leq -\lambda_-=\frac{2c_{n,\sigma}M_1}{1+\sqrt{1+4c_{n,\sigma}M_1R^{-2\sigma+\alpha-\beta}}}\leq c_{n,\sigma}M_1.
	\]
	Moreover,
	\[
	\frac{c_{n,\sigma}M_0}{\sqrt{1+4c_{n,\sigma}M_1}}\leq \frac{c_{n,\sigma}M_0R^{2\sigma-\alpha+\beta}}{\lambda_+-\lambda_-}
	\leq c_{n,\sigma}M_0.
	\]
	For $0\leq \tilde{t}\leq s\leq 1$, the concavity of $1-e^{-u}$ on $[0,1]$ gives $1-e^{-(s-\tilde{t})}\geq(1-e^{-1})(s-\tilde{t})$. Thus
	\begin{align*}
		(1-e^{-1})(s-\tilde{t})\leq e^{-\lambda_-(s-\tilde{t})}
		\bigl(1-e^{-(\lambda_+-\lambda_-)(s-\tilde{t})}\bigr)\leq e^{c_{n,\sigma}M_1}.
	\end{align*}
	Substituting these bounds into the formula for $F_R$, we get
	\[
	\int_{\tilde{t}}^1 (s-\tilde{t})(1-s)^K\,ds \lesssim F(\tilde{t}) \lesssim \int_{\tilde{t}}^1 (1-s)^K\,ds.
	\]
	Since
	\[
	\int_{\tilde{t}}^1 (s-\tilde{t})(1-s)^K\,ds =\frac{(1-\tilde{t})^{K+2}}{(K+1)(K+2)}\quad\text{and}\quad \int_{\tilde{t}}^1 (1-s)^K\,ds=\frac{(1-\tilde{t})^{K+1}}{K+1},
	\]
	we conclude that
	\begin{equation}\label{es_upper_lower_F}
		(1-\tilde{t})^{K+2}\lesssim F(\tilde{t})\lesssim (1-\tilde{t})^{K+1},
		\qquad 0\leq \tilde{t}\leq 1.
	\end{equation}
	From the estimates \eqref{es_A1234}, \eqref{es_A_3A_4}, \eqref{es_A_1A_2}, and \eqref{es_upper_lower_F}, we obtain
	\begin{equation}\label{es_R^-1x_large}
		\big|\rho(x)(\partial_t^2-\partial_t)\phi_R(t,x)      +(-\Delta)^\sigma\phi_R(t,x)\big|\lesssim R^{-2\sigma}(1-R^{\alpha-\beta-2\sigma}t)^{K-2}|R^{-1}x|^{-n-2\sigma-\delta},
	\end{equation}
	for $|R^{-1}x|\geq L$ and $t\in [0,R^{2\sigma-\alpha+\beta}]$, where $L$ is a sufficiently large positive constant. On the other hand, since $\varphi_i\in W^{2,\infty}(\R^n)$ for $i=0,1$, we have $|[(-\Delta)^{\sigma}\varphi_i](R^{-1}x)|\lesssim 1$ uniformly for $R\geq 1$ and $x\in \R^n$. Moreover, $F_R(t)\lesssim (1-R^{\alpha-\beta-2\sigma}t)^{K+1}$ for $t\in [0,R^{2\sigma-\alpha+\beta}]$ by \eqref{es_upper_lower_F}. Therefore, from \eqref{es_A1234} we have the estimate
	\begin{equation}\label{es_R^-1x_small}
		\big|\rho(x)(\partial_t^2-\partial_t)\phi_R(t,x)      +(-\Delta)^\sigma\phi_R(t,x)\big|\lesssim   R^{-2\sigma}(1-R^{\alpha-\beta-2\sigma}t)^{K-2}|R^{-1}x|^{-\alpha+\beta},
	\end{equation}
	for $|R^{-1}x|\leq L$ and $t\in [0,R^{2\sigma-\alpha+\beta}]$.\medskip 
	
	\noindent\textbf{The case $\sigma=1$.}
	Choose a function $\psi\in C_c^\infty(\R^n)$ such that $0\leq\psi\leq 1$, $\psi(x)=1$ for $|x|\leq 1/2$, $\psi(x)>0$ for $|x|<1$, and $\psi(x)=0$ for $|x|\geq 1$. Let $\psi_R(x)=\psi(R^{-1}x)$. We take
	\[
	\phi_R(t,x)=\eta_R(t)\psi_R(x)^{2K}        =\eta(R^{\alpha-\beta-2}t)\psi(R^{-1}x)^{2K}.
	\]
	For $t\in [0,R^{2\sigma-\alpha+\beta}]$ and $0<|x|<R$, we use $R^{\alpha-\beta-2}\leq 1$ and $R^{\alpha-\beta}\rho(x)\lesssim|\tilde{x}|^{-\alpha+\beta}$ to get
	\[
	\begin{aligned}
		\big|\rho(x)(\partial_t^2-\partial_t)\phi_R(t,x)\big|\lesssim R^{\alpha-\beta-2}\rho(x)(1-\tilde{t})^{K-2}\psi(\tilde{x})^{2K}\lesssim R^{-2}(1-\tilde{t})^{K-2}|\tilde{x}|^{-\alpha+\beta}\psi(\tilde{x})^{2K}.
	\end{aligned}
	\]
	Moreover, we have
	\[
	\Delta(\psi^{2K})(x)=2K\psi^{2K-1}(x)\Delta\psi(x)+2K(2K-1)\psi^{2K-2}(x)|\nabla\psi(x)|^2.
	\]
	Therefore,
	\[
	|\Delta\phi_R(t,x)|\lesssim R^{-2}(1-\tilde{t})^K\psi(\tilde{x})^{2K-2}.
	\]
	Since $|R^{-1}x|^{-\alpha+\beta}\geq 1$, it follows that
	\[
	\big|\big[\rho(x)(\partial_t^2-\partial_t)-\Delta\big]\phi_R(t,x)\big|
	\lesssim R^{-2}(1-\tilde{t})^{K-2}
	|\tilde{x}|^{-\alpha+\beta}\psi(\tilde{x})^{2K-2}.
	\]
	We now prove Theorem \ref{thr4.1}.
	\subsection{Proof of blow-up results}
	Based on the test function introduced in the previous section, we carry out the proof of Theorem \ref{thr4.1} and Theorem \ref{thr4.2}. 
	\begin{proof}[Proof of Theorem \ref{thr4.1}]
		Without loss of generality, we may assume $p\leq q$. Let us assume that $(u,v)$ is a global weak solution to \eqref{mainsys2}. We first define the following functionals:
		\begin{align*}
			I_R &:= \int_0^{\infty} \int_{\mathbb{R}^n} \rho(x) b(x)^{-1} |v(t,x)|^p \phi_R(t,x) \, dx dt\\
			&= \int_0^{R^{2\sigma-\alpha+\beta}} \int_{\R^n} \rho(x) b(x)^{-1} |v(t,x)|^p \phi_R(t,x) \, dx dt, \\
			J_R &:= \int_0^{\infty} \int_{\mathbb{R}^n} \rho(x) b(x)^{-1} |u(t,x)|^q \phi_R(t,x) \, dx dt\\
			&= \int_0^{R^{2\sigma-\alpha+\beta}} \int_{\R^n} \rho(x) b(x)^{-1} |u(t,x)|^q \phi_R(t,x) \, dx dt,
		\end{align*}
		where 
		\begin{equation}\label{testfunction}
			\phi_{R}(t,x)=
			\left\{
			\begin{aligned}
				&\eta_R(t)\varphi_{0,R}(x)+F_R(t)\varphi_{1,R}(x),&&\text{ if }0<\sigma<1,\\
				&\eta_R(t)\psi_R(x)^{2K},&&\text{ if }\sigma=1,
			\end{aligned}
			\right.
		\end{equation}
		with $\eta_R,\varphi_{0,R},\varphi_{1,R},F_R$ defined as in the previous section. Since $u_0=v_0=0$, we obtain
		\begin{align}
			0&\leq\int_0^{R^{2\sigma-\alpha+\beta}}\int_{\R^n}\rho(x)b(x)^{-1}|v(t,x)|^p \phi_R(t,x)\,dxdt+\int_{\R^n} u_1(x)\rho(x)\phi_{R}(0,x)\,dx\nonumber\\
			&\leq\int_0^{R^{2\sigma-\alpha+\beta}}\int_{\R^n} u(t,x)\bigl[\rho(x)(\partial_t^2-\partial_t)+(-\Delta)^\sigma\bigr]
			\phi_R(t,x)\,dx\,dt,\label{proofthr4.1_eq1}
		\end{align}
		and
		\begin{align}
			0&\leq\int_0^{R^{2\sigma-\alpha+\beta}}\int_{\R^n}\rho(x)b(x)^{-1}|u(t,x)|^q \phi_R(t,x)\,dxdt+\int_{\R^n} v_1(x)\rho(x)\phi_{R}(0,x)\,dx\nonumber\\
			&\leq\int_0^{R^{2\sigma-\alpha+\beta}}\int_{\R^n} v(t,x)\bigl[\rho(x)(\partial_t^2-\partial_t)+(-\Delta)^\sigma\bigr]
			\phi_R(t,x)\,dx\,dt.
		\end{align}
		Using $\rho(x)b(x)^{-1}=a(x)^{-1}$ and applying H\"older's inequality with $\frac{1}{q}+\frac{1}{q^{\prime}}=1$, we arrive at the following estimate: 
		\begin{align}
			&\left|\int_0^{R^{2\sigma-\alpha+\beta}}\int_{\R^n}
			u(t,x)\bigl[\rho(x)(\partial_t^2-\partial_t)+(-\Delta)^\sigma\bigr]
			\phi_R(t,x)\,dx\,dt\right|\leq J_R^{1/q} \nonumber\\
			&\times\left(\int_0^{R^{2\sigma-\alpha+\beta}}\int_{\R^n}a(x)^{1/(q-1)}\phi_R(t,x)^{-1/(q-1)}\left|\bigl[\rho(x)(\partial_t^2-\partial_t)+(-\Delta)^\sigma\bigr]
			\phi_R(t,x)\right|^{q'}\,dx\,dt\right)^{1/q'}.
			\label{proofthr4.1_eq2}
		\end{align}
		Similarly, we obtain
		\begin{align}
			&\left|\int_0^{R^{2\sigma-\alpha+\beta}}\int_{\R^n}
			v(t,x)\bigl[\rho(x)(\partial_t^2-\partial_t)+(-\Delta)^\sigma\bigr]
			\phi_R(t,x)\,dx\,dt\right| \leq I_R^{1/p}\nonumber\\
			&\times\left(\int_0^{R^{2\sigma-\alpha+\beta}}\int_{\R^n}a(x)^{1/(p-1)}\phi_R(t,x)^{-1/(p-1)}\left|\bigl[\rho(x)(\partial_t^2-\partial_t)+(-\Delta)^\sigma\bigr]
			\phi_R(t,x)\right|^{p'}\,dx\,dt\right)^{1/p'}.
		\end{align}
		
		\noindent We use the change of variables $\tilde{x}=R^{-1}x$ and $\tilde{t}=R^{\alpha-\beta-2\sigma}t$, with $dx\,dt=R^{n+2\sigma-\alpha+\beta}\,d\tilde{x}\,d\tilde{t}$. We split the integral on the right-hand side of \eqref{proofthr4.1_eq2} into integrals over the two regions $|\tilde{x}|\geq L$ and $|\tilde{x}|\leq L$ for a sufficiently large $L$. For $\sigma=1$, the integral on $|\tilde{x}|\geq L$ vanishes because the test function has compact support and $-\Delta$ is local. For $0<\sigma<1$ and $|\tilde{x}|\geq L$, the lower bound in \eqref{es_upper_lower_F} gives
		\[
		\phi_R(t,x)\geq
		F_R(t)\varphi_{1,R}(x)
		\gtrsim (1-\tilde{t})^{K+2}|\tilde{x}|^{-n-2\sigma+\alpha-\beta}.
		\]
		Together with the estimate \eqref{es_R^-1x_large}, this yields
		\begin{align}
			&\int_0^{R^{2\sigma-\alpha+\beta}}\int_{|x|\geq LR}a(x)^{1/(r-1)}\phi_R(t,x)^{-1/(r-1)}\left|\bigl[\rho(x)(\partial_t^2-\partial_t)+(-\Delta)^\sigma\bigr]\phi_R(t,x)\right|^{r'}\,dx\,dt \nonumber\\
			&\lesssim R^{-2\sigma r'+\alpha/(r-1)+n+2\sigma-\alpha+\beta}\left(\int_0^1 (1-\tilde{t})^{K-2-4/(r-1)}\,d\tilde{t}\right)\tron{\int_{|\tilde{x}|\geq L}|\tilde{x}|^{-n-2\sigma+(\beta-r\delta)/(r-1)}\,d\tilde{x}}\label{proofthr4.1_eq3}
		\end{align}
		for $r\in\{p,q\}$. The spatial integral converges because $-n-2\sigma+(\beta-r\delta)/(r-1)<-n$ follows from $\delta>\beta\geq 0$. The time integral converges if $K-2-4/(r-1)>-1$, which holds for $r=p,q$ when $K>1+4/(p-1)$.\medskip
		
		On $|\tilde{x}|\leq L$, when $0<\sigma<1$, we use $\phi_R(t,x)\geq\eta_R(t)\varphi_{0,R}(x)\gtrsim (1-\tilde{t})^K$ and \eqref{es_R^-1x_small}. When $\sigma=1$, one has
		\[
		\begin{aligned}
			\frac{\bigl|[\rho(x)(\partial_t^2-\partial_t)-\Delta]\phi_R(t,x)\bigr|^{r'}}{\phi_R(t,x)^{1/(r-1)}}&\leq C R^{-2r'}(1-\tilde{t})^{K-2r'}|\tilde{x}|^{(-\alpha+\beta)r'}\psi(\tilde{x})^{2K-2r'}\\
			&\lesssim R^{-2r'}(1-\tilde{t})^{K-2r'}|\tilde{x}|^{(-\alpha+\beta)r'},
		\end{aligned}
		\]
		where the last inequality holds because $\psi(\tilde{x})^{2K-2r'}\lesssim 1$. In both cases, we have $a(x)^{1/(r-1)}\lesssim R^{\alpha/(r-1)}|\tilde{x}|^{\alpha/(r-1)}$ and $\alpha/(r-1)+(-\alpha+\beta)r'=-\alpha+\beta r'$. Thus, we arrive at
		\begin{align}
			&\int_0^{R^{2\sigma-\alpha+\beta}}\int_{|x|<LR}
			a(x)^{1/(r-1)}\phi_R(t,x)^{-1/(r-1)}\left|\bigl[\rho(x)(\partial_t^2-\partial_t)+(-\Delta)^\sigma\bigr]
			\phi_R(t,x)\right|^{r'}\,dx\,dt \nonumber\\
			&\quad\lesssim R^{-2\sigma r'+\alpha/(r-1)+n+2\sigma-\alpha+\beta}
			\left(\int_0^1 (1-\tilde{t})^{K-2r'}\,d\tilde{t}\right)\tron{\int_{|\tilde{x}|< L}|\tilde{x}|^{-\alpha+\beta r'}\,d\tilde{x}}
			\label{proofthr4.1_eq4}
		\end{align}
		for $r\in\{p,q\}$. The spatial integral is finite since $\alpha<2\sigma<n$ and $\beta\geq 0$ give $-\alpha+\beta r'>-n$. The time integral is finite if $K-2r'>-1$ or, equivalently, if $K>1+2/(r-1)$. We therefore choose
		\[
		K>\max\left\{2,p',1+\frac{4}{p-1}\right\}.
		\]
		Using \eqref{proofthr4.1_eq4} and, when $0<\sigma<1$, also \eqref{proofthr4.1_eq3}, we obtain
		\begin{align}
			&\left(\int_0^{R^{2\sigma-\alpha+\beta}}\int_{\R^n}
			a(x)^{1/(r-1)}\phi_R(t,x)^{-1/(r-1)} \left|\bigl[\rho(x)(\partial_t^2-\partial_t)+(-\Delta)^\sigma\bigr]\phi_R(t,x)\right|^{r'}\,dx\,dt\right)^{1/r'} \nonumber\\
			&\quad\lesssim R^{-2\sigma+\alpha/r+(n+2\sigma-\alpha+\beta)/r'}= R^{-2\sigma+\alpha+(n+2\sigma-2\alpha+\beta)/r'}.
			\label{proofthr4.1_eq5}
		\end{align}
		Taking $r=q$ in \eqref{proofthr4.1_eq5} and using \eqref{proofthr4.1_eq1} and \eqref{proofthr4.1_eq2}, we obtain
		\begin{equation}\label{proofthr4.1_eq6}
			I_R+\int_{\R^n}u_1(x)\rho(x)\phi_R(0,x)dx\lesssim J_R^{1/q} R^{-2\sigma+\alpha+(n+2\sigma-2\alpha+\beta)/q'}.
		\end{equation}
		Similarly, we get
		\begin{equation}\label{proofthr4.1_eq7}
			J_R+\int_{\R^n}v_1(x)\rho(x)\phi_R(0,x)dx\lesssim I_R^{1/p} R^{-2\sigma+\alpha+(n+2\sigma-2\alpha+\beta)/p'}.
		\end{equation}
		We now divide the proof into two cases.
		
		\noindent {\bf Case 1. $m=1$.}
		
		\noindent Both choices of $\phi_R$ are uniformly bounded at $t=0$, and $\phi_R(0,x)\to 1$ at each fixed $x$. For $\sigma=1$, we have $\psi(R^{-1}x)=1$ for $R$ sufficiently large. For $0<\sigma<1$, we have $\varphi_{1,R}(x)=0$ for $R$ sufficiently large and $\varphi_{0,R}(x)\to 1$, with $F_R(0)$ uniformly bounded by \eqref{es_upper_lower_F}. By the Lebesgue dominated convergence theorem, we have
		\[
		\begin{aligned}
			\int_{\R^n} u_1(x)\rho(x)\phi_R(0,x)\,dx
			&\to \int_{\R^n}u_1(x)\rho(x)\,dx>0,\\
			\int_{\R^n} v_1(x)\rho(x)\phi_R(0,x)\,dx
			&\to \int_{\R^n}v_1(x)\rho(x)\,dx>0,
		\end{aligned}
		\]
		as $R\to \infty$. Hence, we can choose $R$ large enough that
		\[
		\begin{aligned}
			\int_{\R^n} u_1(x)\rho(x)\phi_R(0,x)\,dx
			&\geq \frac{1}{2}\int_{\R^n}u_1(x)\rho(x)\,dx>0,\\
			\int_{\R^n} v_1(x)\rho(x)\phi_R(0,x)\,dx
			&\geq \frac{1}{2}\int_{\R^n}v_1(x)\rho(x)\,dx>0.
		\end{aligned}
		\]
		We then deduce from \eqref{proofthr4.1_eq6} that
		\begin{equation}\label{es_IR_m=1}
			0<I_R+\int_{\R^n}u_1(x)\rho(x)\,dx\lesssim J_R^{1/q} R^{-2\sigma+\alpha+(n+2\sigma-2\alpha+\beta)/q'}.
		\end{equation}
		Similarly, we have
		\begin{equation}\label{es_JR_m=1}
			0<J_R+\int_{\R^n}v_1(x)\rho(x)\,dx\lesssim I_R^{1/p} R^{-2\sigma+\alpha+(n+2\sigma-2\alpha+\beta)/p'}.
		\end{equation}
		Substituting \eqref{es_IR_m=1} into \eqref{es_JR_m=1} gives  
		\begin{equation}\label{proofthr4.1_eq12}
			\begin{aligned}
				0<\tron{J_R+\int_{\R^n}v_1(x)\rho(x)\,dx}^{\frac{pq-1}{pq}}\lesssim R^{\frac{(pq-1)(n-\alpha+\beta)-(q+1)(2\sigma-\alpha)}{pq}}.
			\end{aligned}
		\end{equation}
		Assumption \eqref{thr4.1_critcurve} is equivalent to 
		\begin{equation}\label{es_exponent_negative_m=1}
			\frac{(pq-1)(n-\alpha+\beta)-(q+1)(2\sigma-\alpha)}{pq}<0.
		\end{equation}
		Letting $R \to \infty$ in \eqref{proofthr4.1_eq12} and using \eqref{es_exponent_negative_m=1}, we obtain a contradiction. Therefore, there is no global weak solution to \eqref{mainsys}.
		
		\noindent {\bf Case 2. $m>1$.}
		
		\noindent Under the assumption \eqref{thr4.1_initialdata_con_m>1}, we use
		$0\leq\phi_R(0,x)\leq 1$ for $|x|\leq 1$ and $\phi_R(0,x)\geq c>0$ for $R/4\leq |x|\leq R/2$, uniformly in $R\geq 1$. On the annulus, the lower bound $c=1$ for $\sigma=1$ and $c=(5/4)^{-M}$ for $0<\sigma<1$. We estimate the initial terms as follows:
		\begin{align}
			\int_{\R^n}\rho(x)u_1(x)\phi_R(0,x)\,dx&\geq c\int_{R/4\leq |x|\leq R/2}\rho(x)u_1(x)\;dx-\int_{|x|\leq 1}\rho(x)|u_1(x)|dx\nonumber\\
			&\gtrsim R^{n-\alpha+\beta-\frac{n-\alpha+\beta}{m}}(\log(R))^{-1},\label{proofthr4.1_eq13}
		\end{align}
		for $R>>1$. Similarly, one has
		\begin{equation}\label{proofthr4.1_eq14}
			\int_{\R^n}\rho(x)v_1(x)\phi_R(0,x)\,dx\geq CR^{n-\alpha+\beta-\frac{n-\alpha+\beta}{m}}(\log(R))^{-1}. 
		\end{equation}
		Substituting \eqref{proofthr4.1_eq13} and \eqref{proofthr4.1_eq14} into \eqref{proofthr4.1_eq6} and \eqref{proofthr4.1_eq7} yields
		\begin{equation}\label{proofthr4.1_eq15}
			R^{n-\alpha+\beta-\frac{n-\alpha+\beta}{m}}+I_R\log(R)
			\lesssim J_R^{\frac{1}{q}}R^{-2\sigma+\alpha+\frac{n+2\sigma-2\alpha+\beta}{q^{\prime}}}\log(R),
		\end{equation}
		and
		\begin{equation}\label{proofthr4.1_eq16}
			R^{n-\alpha+\beta-\frac{n-\alpha+\beta}{m}}+J_R\log(R)
			\lesssim I_R^{\frac{1}{p}}R^{-2\sigma+\alpha+\frac{n+2\sigma-2\alpha+\beta}{p^{\prime}}}\log(R).
		\end{equation}
		We deduce from \eqref{proofthr4.1_eq15} and \eqref{proofthr4.1_eq16} that 
		\begin{equation}\label{proofthr4.1_eq17}
			R^{n-\alpha+\beta-\frac{n-\alpha+\beta}{m}}+I_R\log(R)
			\lesssim I_R^{\frac{1}{pq}}
			R^{\frac{(pq-1)(n-\alpha+\beta)-(p+1)(2\sigma-\alpha)}{pq}}\log(R),
		\end{equation}
		and
		\begin{equation}\label{proofthr4.1_eq18}
			R^{n-\alpha+\beta-\frac{n-\alpha+\beta}{m}}+J_R\log(R)
			\lesssim J_R^{\frac{1}{pq}}
			R^{\frac{(pq-1)(n-\alpha+\beta)-(q+1)(2\sigma-\alpha)}{pq}}\log(R).
		\end{equation}
		Applying the inequality
		\[
		Ay^s-y\leq A^{\frac{1}{1-s}}\text{ for any }A>0, y\geq 0,\text{ and }0<s<1
		\]
		to \eqref{proofthr4.1_eq18} gives
		\[
		\begin{aligned}
			R^{n-\alpha+\beta-\frac{n-\alpha+\beta}{m}}
			\lesssim \left(R^{\frac{(pq-1)(n-\alpha+\beta)-(q+1)(2\sigma-\alpha)}{pq}}\right)^{\frac{pq}{pq-1}}\log(R)= R^{n-\alpha+\beta-\frac{(2\sigma-\alpha)(1+q)}{pq-1}}\log(R).
		\end{aligned}
		\]
		This leads to 
		\[
		1\lesssim R^{\frac{n-\alpha+\beta}{m}-\frac{(2\sigma-\alpha)(1+q)}{pq-1}}\log(R),
		\]
		which is a contradiction to the assumption that $\frac{pq-1}{q+1}<\frac{m(2\sigma-\alpha)}{n-\alpha+\beta}$. We complete the proof of this theorem.
	\end{proof}
	
	Finally, we consider the case in which $p,q$ lie on the critical curve when $m=1$. The following proof combines the test function constructed in the proof of Theorem \ref{thr4.1} with the argument used to treat the critical case.
	
	\begin{proof}[Proof of Theorem \ref{thr4.2}]
		Let $(u,v)$ be a global weak solution to \eqref{mainsys2}. Since $p\leq q$, condition \eqref{thr4.2_critcurve} gives
		\begin{equation}\label{equal=0}
			\frac{(pq-1)(n-\alpha+\beta)-(q+1)(2\sigma-\alpha)}{pq}=0.
		\end{equation}
		For $R>>1$, we choose the test function as in \eqref{testfunction}. We define $I_R$ and $J_R$ as in the proof of Theorem \ref{thr4.1}. The Lebesgue dominated convergence theorem and \eqref{thr4.1_initialdata_con_m=1} show that both initial integrals are positive for all sufficiently large $R$. Repeating the steps in the proof of the subcritical case, we obtain \eqref{proofthr4.1_eq6} and \eqref{proofthr4.1_eq7}. Combining these inequalities and using \eqref{equal=0}, we obtain $J_R\lesssim J_R^{1/(pq)}$ for sufficiently large $R$. Thus, $J_R$ is bounded as $R\to\infty$. Since $\phi_{R}(t,x)\to 1$ for each fixed $(t,x)$, Fatou's lemma gives
		\begin{equation}\label{proofthr4.2_eq1}
			\int_0^\infty\int_{\R^n}a(x)^{-1}|u(t,x)|^q\,dx\,dt<\infty.
		\end{equation}
		For $|x|\leq\sqrt R$, the estimate leading to \eqref{proofthr4.1_eq4} with $r=q$ gives
		\begin{align*}
			&\left(
			\int_0^{R^{2\sigma-\alpha+\beta}}\int_{|x|\leq\sqrt R}a(x)^{1/(q-1)}\phi_R(t,x)^{-1/(q-1)}\left|\bigl[\rho(x)(\partial_t^2-\partial_t)+(-\Delta)^\sigma\bigr]\phi_R(t,x)\right|^{q'}\,dx\,dt\right)^{1/q'}\\
			&\quad\lesssim R^{-2\sigma+\alpha+\frac{n+2\sigma-2\alpha+\beta}{q'}}\left(\int_{|\tilde{x}|\leq R^{-1/2}}|\tilde{x}|^{-\alpha+\beta q'}\,d\tilde{x}\right)^{1/q'}\lesssim R^{-2\sigma+\alpha+\frac{n+2\sigma-2\alpha+\beta}{q'}}R^{-\frac{n-\alpha+\beta q'}{2q'}}.
		\end{align*}
		On $|x|>\sqrt R$, we use \eqref{proofthr4.1_eq5} with $r=q$.
		Since $\phi_R$ is uniformly bounded, H\"older's inequality on the two
		regions gives
		\begin{align*}
			&\left|
			\int_0^\infty\int_{\mathbb R^n}
			u(t,x)\bigl[\rho(x)(\partial_t^2-\partial_t)+(-\Delta)^\sigma\bigr]
			\phi_R(t,x)\,dx\,dt
			\right|\\
			&\quad\lesssim
			R^{-2\sigma+\alpha+\frac{n+2\sigma-2\alpha+\beta}{q'}}
			\Bigg[
			R^{-\frac{n-\alpha+\beta q'}{2q'}}
			\left(\int_0^\infty\int_{\mathbb R^n}
			a(x)^{-1}|u(t,x)|^q\,dx\,dt\right)^{1/q}\\
			&\qquad\qquad
			+\left(\int_0^\infty\int_{|x|>\sqrt R}
			a(x)^{-1}|u(t,x)|^q\,dx\,dt\right)^{1/q}
			\Bigg].
		\end{align*}
		We deduce from \eqref{proofthr4.2_eq1} and $n-\alpha+\beta q'>0$ that
		\[
		R^{-\frac{n-\alpha+\beta q'}{2q'}}
		\left(\int_0^\infty\int_{\mathbb R^n}
		a(x)^{-1}|u(t,x)|^q\,dx\,dt\right)^{1/q}
		+\left(\int_0^\infty\int_{|x|>\sqrt R}
		a(x)^{-1}|u(t,x)|^q\,dx\,dt\right)^{1/q}\to 0
		\]
		as $R\to \infty$. Using the weak identity for $u$ and the positivity of the initial term
		for sufficiently large $R$, we obtain
		\begin{equation}\label{es_IR_last}
			I_R=o\!\left(R^{-2\sigma+\alpha+\frac{n+2\sigma-2\alpha+\beta}{q'}}\right)
			\qquad\text{as }R\to\infty.
		\end{equation}
		Substituting \eqref{es_IR_last} into the estimate \eqref{es_JR_m=1} and invoking \eqref{equal=0}, we have
		\begin{align*}
			0<\int_{\mathbb{R}^n}\rho(x)v_1(x)\,dx\lesssim R^{-2\sigma+\alpha+\frac{n+2\sigma-2\alpha+\beta}{p'}}I_R^{1/p}=\left(\frac{I_R}{R^{-2\sigma+\alpha+\frac{n+2\sigma-2\alpha+\beta}{q'}}}\right)^{1/p}\to 0,
		\end{align*}
		as $R\to\infty$, which gives a contradiction.
	\end{proof}
	\appendix
	\section{Auxiliary inequalities for weighted spaces}
	\subsection{Weighted Gagliardo-Nirenberg inequalities}
	\begin{lemma}\cite[Theorem 1.6]{Duarte2023}\label{WGN}
		Suppose that $1<r_1,r_2,r_3<\infty, 0 \leq \mu_1<\mu_2, \mu_1/\mu_2 \leq \theta \leq 1, \gamma_2 \in(-n/r_2, n/r_2^{\prime})$, $\gamma_3 \in (-n/r_3, n/r_3^{\prime})$, and $\gamma_1>-n/r_1$. Assume that these parameters satisfy
		$$
		\frac{1}{r_1}-\frac{\mu_1-\gamma_1}{n}=\theta\left(\frac{1}{r_2}-\frac{\mu_2-\gamma_2}{n}\right)+(1-\theta)\left(\frac{1}{r_3}+\frac{\gamma_3}{n}\right)
		$$
		and
		$$
		0 \leq \theta \gamma_2+(1-\theta) \gamma_3-\gamma_1 \leq \theta \mu_2-\mu_1.
		$$
		Then it follows that
		$$
		\left\||x|^{\gamma_1}D^{\mu_1} f\right\|_{L^{r_1}\left(\mathbb{R}^n\right)} \lesssim\left\||x|^{\gamma_2} D^{\mu_2} f\right\|^{\theta}_{L^{r_2}\left(\mathbb{R}^n\right)}\||x|^{\gamma_3} f\|^{1-\theta}_{L^{r_3}\left(\mathbb{R}^n\right)}, \forall f \in \mathcal{S}\left(\mathbb{R}^n\right).
		$$
	\end{lemma}
	\begin{lemma}\cite[Lemma 5.1]{Dao2019} \label{lem2.6}
		Let $\alpha, \beta \in \mathbb{R}$. Then the following inequality holds
		$$
		\int_{0}^{t}(1+t-\tau)^{-\alpha}(1+\tau)^{-\beta} \; d \tau \lesssim \begin{cases}(1+t)^{-\min \{\alpha, \beta\}} & \text { if } \max \{\alpha, \beta\}>1, \\ (1+t)^{-\min \{\alpha, \beta\}} \log (e+t) & \text { if } \max \{\alpha, \beta\}=1, \\ (1+t)^{1-\alpha-\beta} & \text { if } \max \{\alpha, \beta\}<1.
		\end{cases}
		$$
	\end{lemma}
	\begin{lemma}\cite[Lemma 2.4]{Anhblowup}\label{lem4.1}
		Let $s\in(0,1]$ and let $\varphi$ be a smooth function satisfying $\varphi,D^2\varphi\in L^\infty(\R^n)$. For any $R>0$, let $\varphi_R$ be a function defined by
		$$ \varphi_R(x):= \varphi\big(R^{-1} x\big) $$
		for all $x \in \R^n$. Then $(-\Delta)^s (\varphi_R)$ satisfies the following scaling property for all $x \in \R^n$
		$$(-\Delta)^s (\varphi_R)(x)= R^{-2s}\big((-\Delta)^s \varphi \big)\big(R^{-1} x\big). $$
	\end{lemma}
	
	\section*{Acknowledgments}
	{\rm
		Tang Trung Loc was funded through the PhD Scholarship Programme of the Vingroup Innovation Foundation (VINIF), code VINIF.2025.TS01. The authors would also like to thank Prof. Matteo Muratori (Politecnico di Milano, Italy) for helpful advice in the preparation of this paper.  
	}
	
\end{document}